\documentclass[11pt,reqno]{amsart}
\usepackage[T1]{fontenc}
\usepackage[utf8]{inputenc}
\usepackage{lmodern}
\usepackage{amsmath,amssymb,amsthm,mathtools}
\usepackage[margin=29mm]{geometry}
\usepackage[expansion=false]{microtype}
\usepackage{enumitem}
\usepackage{needspace}
\usepackage{xcolor}
\usepackage[colorlinks=true,linkcolor=blue!50!black,citecolor=blue!50!black,urlcolor=blue!50!black]{hyperref}
\hypersetup{pdftitle={Independence of the star-or-inflation alternative for ends of degree aleph-one},pdfauthor={Gabriel Fernandes}}
\allowdisplaybreaks[2]
\newtheorem{theorem}{Theorem}[section]
\newtheorem{lemma}[theorem]{Lemma}
\newtheorem{proposition}[theorem]{Proposition}

\numberwithin{equation}{section}
\theoremstyle{definition}
\newtheorem{definition}[theorem]{Definition}
\newtheorem*{definition*}{Definition}
\theoremstyle{remark}

\newcommand{\treeht}{\operatorname{ht}}
\newcommand{\pred}{\operatorname{pred}}
\newcommand{\Infl}[1]{#1\mathbin{\#}\mathbb N}
\newcommand{\dom}{\operatorname{dom}}
\newcommand{\ran}{\operatorname{ran}}
\newcommand{\eps}{\varepsilon}
\newcommand{\restrict}{\mathbin{\upharpoonright}}
\title[The star-or-inflation alternative]{Independence of the star-or-inflation alternative\\for ends of degree $\aleph_1$}
\author{Gabriel Fernandes}
\address{Instituto de Ci\^encias Matem\'aticas e de Computa\c{c}\~ao -- ICMC,
Universidade de S\~ao Paulo -- Campus de S\~ao Carlos,
Avenida Trabalhador S\~ao-carlense, 400, Centro,
13566-590 S\~ao Carlos, SP, Brazil}
\email{fernandes@icmc.usp.br}
\thanks{The author was supported in part by grant \#2025/09425-1,
S\~ao Paulo Research Foundation (FAPESP)}
\date{21 December 2026}
\begin{document}
\begin{abstract}
We show that the answer to a question of Geschke, Kurkofka, Melcher
and Pitz is independent of ZFC. They asked whether every end of degree
$\aleph_1$ contains an $\aleph_1$-star of rays or a subdivision of the
ray inflation of a sparse graph on an Aronszajn tree, with the sparse
graph satisfying their finite boundary condition. Under $\diamondsuit_{\omega_1}$ we construct
a connected graph with exactly one end, of degree $\aleph_1$. The graph
contains neither an $\aleph_1$-star of rays nor a subdivision of the ray
inflation of any sparse graph on an $\omega_1$-tree. If
$\mathfrak p>\aleph_1$, every end of degree $\aleph_1$ without such a star
contains a subdivision of the ray inflation of a sparse graph on a special
Aronszajn tree. The sparse graph satisfies the finite boundary condition,
and every ray of the subdivision belongs to the given end. The proof of
the positive result uses pseudointersections to obtain a vertex coloring
from which the subdivision is constructed.
\end{abstract}
\maketitle

\section{Introduction}\label{sec:introduction}

Geschke, Kurkofka, Melcher and Pitz proved that Halin's end degree
conjecture fails at $\aleph_1$ \cite[Theorem~6.6]{GKMP}. They then asked
whether every end of degree $\aleph_1$ contains an $\aleph_1$-star of
rays or a subdivision of a ray inflation of an Aronszajn tree as in
that theorem \cite[Question~2]{GKMP}. Let $\Phi$ denote this assertion,
where the sparse graph satisfies the finite boundary condition
\eqref{m:eq:star} of \cite[Proposition~6.4]{GKMP}. We also consider
the following weaker assertion.
\begin{quote}
\noindent$(\Psi)$ For every graph $G$ and every end $\eps$ of $G$
of degree $\aleph_1$, either $\eps$ contains an $\aleph_1$-star of rays,
or there are an $\omega_1$-tree $T$ and a sparse $T$-graph $G_T$ such
that $\eps$ contains a subdivision of $\Infl{G_T}$.
\end{quote}
The terms used here are defined in Section~\ref{sec:preliminaries}.
Since every Aronszajn tree is an $\omega_1$-tree, we have
\[
 \mathsf{ZFC}\vdash(\Phi\Longrightarrow\Psi).
\]
Let $\mathfrak p$ be the least cardinality of a family
$\mathcal A\subseteq[\omega]^\omega$ such that every finite
intersection of members of $\mathcal A$ is infinite and
$\mathcal A$ has no infinite pseudointersection. An infinite
set $L\subseteq\omega$ is a pseudointersection of $\mathcal A$
if $L\subseteq^* A$ for every $A\in\mathcal A$, where
$L\subseteq^* A$ means that $L\setminus A$ is finite. We prove
\[
 \mathsf{ZFC}+\diamondsuit_{\omega_1}\vdash\neg\Psi,
 \qquad
 \mathsf{ZFC}+(\mathfrak p>\aleph_1)\vdash\Phi.
\]
The counterexample in Theorem~\ref{d:thm:main} excludes subdivisions of
ray inflations over every $\omega_1$-tree. Under $\mathfrak p>\aleph_1$,
Theorem~\ref{m:thm:main} gives a special Aronszajn tree and a sparse
graph satisfying \eqref{m:eq:star}. By Bell's theorem \cite{Bell},
$\mathfrak p>\aleph_1$ is equivalent to Martin's axiom for
$\sigma$-centered partial orders and families of at most $\aleph_1$
dense sets. The hypotheses $\diamondsuit_{\omega_1}$ and
$\mathfrak p>\aleph_1$ are each consistent relative to ZFC.
Thus both $\Phi$ and $\Psi$ are independent of ZFC if ZFC is consistent.

Aurichi, Fernandes and Magalh\~aes J\'unior study
isomorphisms of entire ray inflations onto subdivisions
\cite[Theorem~4.2]{AFM} and embeddings of unsubdivided inflations
\cite[Corollary~5.6]{AFM}. The subgraph problem for subdivisions of the
full inflations considered there appears in \cite[Conjecture~7.3]{AFM}.
That conjecture concerns a full ray inflation over a non-special tree,
whereas our counterexample is a spanning subgraph of a ray inflation
over a special tree.

In Section~\ref{d:sec:statement}, diamond determines which ladder
edges to retain at each limit node. At a level where diamond predicts
a coloring, each cone has only finitely many lower neighbors of one
of the two colors. A subdivision would give a coloring for which,
on a club of levels, some cone has infinitely many lower neighbors
of each color.

For the positive result, we construct an increasing sequence of
countable vertex sets. The components of their complements, together
with a fixed special Aronszajn tree, give the tree used in the ray
inflation. Using $\mathfrak p>\aleph_1$, we choose a common bound
on the possible lower endpoints of ladder edges crossing each node.
We then construct a coloring of the layers by natural numbers.
Distinct colors distinguish the images of the original vertices
and the interiors of the paths replacing the edges of the inflation.
The coloring permits us to choose all ladder entries and paths
while preserving \eqref{m:eq:star}.

\section{Definitions and a special Aronszajn tree}\label{sec:preliminaries}

All graphs are undirected and simple. A path is a finite sequence
of distinct vertices with consecutive vertices adjacent. We allow
a path of length zero at a single vertex. A \emph{ray} is a one-way
infinite path with distinct vertices. For $W\subseteq V(L)$ write
$L[W]$ for the induced subgraph and $L-Z$ for $L[V(L)\setminus Z]$
when $Z\subseteq V(L)$.

\begin{definition*}[Ends]
An \emph{end} of $L$ is an equivalence class
of rays, where two rays are equivalent if for every finite
$Z\subseteq V(L)$ there is a component of $L-Z$ containing a tail of
each. For an end $\eta$ and finite $Z\subseteq V(L)$, write $K_L(\eta,Z)$
for the component that contains a tail of every ray in $\eta$. Existence
follows from the equivalence of the rays, and uniqueness follows from
the fact that any two tails of a fixed ray intersect. An end has degree
$\aleph_1$ if $\aleph_1$ is the maximum cardinality of a family of
pairwise vertex-disjoint rays in the end.
\end{definition*}

We use vertex disjointness
throughout, and identify a path or ray with its vertex set in set
operations. Write $[W]^{<\omega}$ for the set of finite subsets of $W$.
For cardinals we use $\sup\varnothing=0$.
For $D\subseteq V(L)$ and an $x$--$y$ path $P$, write
\[
 N_L(D)=\{v\in V(L)\setminus D:(\exists u\in D)\ uv\in E(L)\},
 \qquad P^\circ=V(P)\setminus\{x,y\}.
\]

\begin{definition*}[Stars of rays]
An \emph{$\aleph_1$-star of rays} consists of a center ray $R$ and leaf
rays $R_i$, $i<\omega_1$, all pairwise disjoint. For each $i$ there
is an infinite family of pairwise disjoint
$R_i$--$R$ paths. Each path has one endpoint on $R_i$ and one on $R$
and meets the union of the rays only at those endpoints. Any common
vertex of paths belonging to different leaves is an endpoint on $R$.
In particular the subgraphs obtained from the leaves and their
connecting paths by deleting $V(R)$ are pairwise disjoint.
It is an \emph{$\aleph_1$-star of rays in $\eta$} if $R$ and all
$R_i$ belong to $\eta$.
\end{definition*}

In fact, the center and all leaves of a star belong to the same end.
Fix $i<\omega_1$ and a finite $Z\subseteq V(L)$. Choose tails
$R'\subseteq R$ and $R'_i\subseteq R_i$ disjoint from $Z$. Put
\[
 F=Z\cup(V(R)\setminus V(R'))\cup(V(R_i)\setminus V(R'_i)).
\]
The set $F$ is finite. The paths for $R_i$ are pairwise disjoint, so
only finitely many meet $F$. One of these paths avoids $F$ and joins
$R'_i$ to $R'$. Thus the tails lie in one component of $L-Z$. This
holds for every $i$ and every finite $Z$, so all rays of the star
belong to the end of $R$.

\begin{definition*}[Subdivisions]
A \emph{subdivision} of a graph $A$ in $G$ consists of an injection
$f:V(A)\to V(G)$ and, for each $ab\in E(A)$, a path of positive length
in $G$ with endpoints $f(a)$ and $f(b)$. The interiors of distinct
paths are disjoint and avoid $f[V(A)]$, the set of \emph{original
vertices} of the subdivision. The subdivision is the subgraph with
these original vertices and the vertices and edges of the chosen
paths. An end of $G$ contains the subdivision if every ray of this
subgraph belongs to the end in $G$.
\end{definition*}

\begin{definition*}[Trees]
An \emph{order tree} is a partially ordered set $(T,\leq_T)$ with a
least element, called the root, in which the strict predecessors of
each $t\in T$ are well-ordered by $<_T$. Their order type is the height
$\treeht_T(t)$. The height of $T$ is
$\sup\{\treeht_T(t)+1:t\in T\}$. For an ordinal $\alpha$ write
\[
 T^\alpha=\{t:\treeht_T(t)=\alpha\},\qquad
 T^{<\alpha}=\bigcup_{\beta<\alpha}T^\beta.
\]
For $\beta<\treeht_T(t)$, the predecessor in position $\beta$ has
height $\beta$, since its own predecessors are precisely the nodes
preceding it in the well-order below $t$. Denote this predecessor by
$t\restrict\beta$, and set $t\restrict\treeht_T(t)=t$. If
$\treeht_T(t)=\gamma+1$, write $\pred(t)=t\restrict\gamma$ for its
immediate predecessor. A \emph{limit node} has nonzero limit height.
An \emph{$\omega_1$-tree} has height $\omega_1$ and countable levels.
For every $\alpha<\omega_1$ such a tree has a node of height
$\alpha$, since any node above level $\alpha$ has an ancestor
there. An $\omega_1$-tree is \emph{Aronszajn} if every chain is countable,
and \emph{special} if some $h:T\to\omega$ is injective on each chain.
\end{definition*}

Every special $\omega_1$-tree is Aronszajn, since the restriction
of $h$ to each chain is injective.

\begin{definition}[{\cite[Definition~6.1]{GKMP}}]\label{d:def:inflation}
Let $T$ be an $\omega_1$-tree. A \emph{sparse $T$-graph} $G_T$ has
vertex set $T$. Each successor node $t$ is joined to $\pred(t)$.
For each limit node $t$, choose a strictly increasing
sequence of predecessors
\[
 \ell_0(t)<_T \ell_1(t)<_T\cdots<_T t
\]
cofinal below $t$, meaning that every $v<_T t$ satisfies
$v\le_T \ell_n(t)$ for some $n<\omega$. This sequence is the
\emph{ladder} at $t$. Include the edges $t\ell_n(t)$ for all
$n<\omega$. The predecessor edges and the ladder edges form the
entire edge set of $G_T$.

The \emph{ray inflation} $\Infl{G_T}$ has vertex set $T\times\omega$,
where $\mathbb N=\omega=\{0,1,2,\ldots\}$. Its edges are exactly the following, for $n<\omega$.
\begin{enumerate}[label=\textup{(\arabic*)}]
\item The horizontal edges $(t,n)(t,n+1)$ for every $t\in T$.
\item The successor edges $(t,n)(\pred(t),n)$ for every successor $t$.
\item The ladder edges $(t,n)(\ell_n(t),n)$ for every limit node $t$.
\end{enumerate}
The horizontal edges at $t$ form the \emph{horizontal ray} $R_t$.
In (3) the index $n$ denotes the position of $\ell_n(t)$ in the
increasing enumeration of the ladder at $t$. Both endpoints of
the corresponding edge have second coordinate $n$.
\end{definition}

The additional condition on the sparse graph used in
\cite[Proposition~6.4 and Theorem~6.6]{GKMP} is
\begin{equation}\tag{$\star$}\label{m:eq:star}
\forall v\in T\ \exists F_v\in[\{a\in T:a<_T v\}]^{<\omega}\quad
 \forall a,s\in T:\quad
 (a<_T v<_T s\ \wedge\ as\in E(G_T))\ \Longrightarrow\ a\in F_v.
\end{equation}
For each $v$, the lower neighbors of nodes strictly above $v$ that lie
strictly below $v$ are thus all contained in a single finite set $F_v$.

\begin{lemma}\label{lem:aux-tree}
There is an $\omega_1$-tree $U$ and a map $h_U:U\to\omega$ injective on
every chain. Every node of $U$ has an extension at every higher level.
In particular $U$ is a special Aronszajn tree.
\end{lemma}

\begin{proof}
We order strictly increasing sequences of rationals by extension.
A node of height $\alpha$ will be a sequence $t$ with domain
$\alpha+1$. Write $\rho(t)=t(\alpha)$ for its last term. We shall
choose a countable set $U^\alpha$ of such sequences for each
$\alpha<\omega_1$.

To retain a rational upper bound for all terms chosen below a limit
level, we require that a node can be extended to any higher level while
keeping its last term below any prescribed rational greater than its
current last term. More precisely, we impose the following requirements
at level $\alpha$.
\begin{enumerate}[label=\textup{(\roman*)}]
\item For each $t\in U^\alpha$ and $\gamma<\alpha$,
\[
 \langle t(\xi):\xi\le\gamma\rangle\in U^\gamma.
\]
\item For each $\gamma<\alpha$, $s\in U^\gamma$ and $q\in\mathbb Q$
with $\rho(s)<q$, there is a $t\in U^\alpha$ such that
\[
 s\subseteq t,\qquad \rho(t)<q.
\]
\end{enumerate}

Set $U^0=\{\langle 0\rangle\}$. Both requirements are vacuous at
level $0$. Suppose that $0<\alpha<\omega_1$ and the levels below
$\alpha$ have been constructed. We give a single construction of
$U^\alpha$ for successor and limit ordinals $\alpha$.

Fix $s\in U^\gamma$ for some $\gamma<\alpha$ and a rational
$q>\rho(s)$. We will construct one extension of $s$ at level
$\alpha$ with last term
\[
 r=\frac{\rho(s)+q}{2}.
\]
Thus $\rho(s)<r<q$. The terms we add at indices strictly below
$\alpha$ will all be less than $r$.

Since $\alpha$ is countable and nonzero, choose a sequence
$(\eta_n)_{n<\omega}$ with range $\alpha$, allowing repetitions.
Starting at the level of $s$, set
\[
 \beta_0=\gamma,\qquad
 \beta_{n+1}=\max\{\beta_n,\eta_n\}\qquad(n<\omega).
\]
Every $\beta_n$ is below $\alpha$. The sequence is nondecreasing
and satisfies
\[
 \bigcup_{n<\omega}(\beta_n+1)=\alpha.
\]
Indeed, given $\xi<\alpha$, take $n$ with $\xi=\eta_n$. Then
$\xi\le\beta_{n+1}$. In particular, if $\alpha$ is a successor,
this sequence reaches its immediate predecessor and stays there.

We now choose $s_n\in U^{\beta_n}$ with $s_0=s$ so that
\[
 s_n\subseteq s_{n+1},\qquad \rho(s_n)<r\qquad(n<\omega).
\]
Suppose we have chosen $s_n$. If $\beta_{n+1}=\beta_n$, take
$s_{n+1}=s_n$. If $\beta_n<\beta_{n+1}$, apply (ii) at the
already constructed level $\beta_{n+1}$ to $s_n$ and the bound $r$.
This gives an extension $s_{n+1}\in U^{\beta_{n+1}}$ with
$\rho(s_{n+1})<r$.

The union $s_*=\bigcup_{n<\omega}s_n$ is a function with domain
$\bigcup_{n<\omega}(\beta_n+1)=\alpha$. For each $\xi<\alpha$,
take $n$ such that $\xi\le\beta_n$. We have
\[
 s_*(\xi)=s_n(\xi)\le\rho(s_n)<r.
\]
If $\zeta<\xi$, both values occur in the same sequence $s_n$, so
$s_*(\zeta)<s_*(\xi)$. It follows that
\[
 t=s_*\cup\{(\alpha,r)\}
\]
is strictly increasing. This sequence extends $s$ and has last
term $r<q$, as required in (ii). For each $\delta<\alpha$,
choose $n$ with $\delta\le\beta_n$. Then
\[
 \langle t(\xi):\xi\le\delta\rangle
   =\langle s_n(\xi):\xi\le\delta\rangle\in U^\delta.
\]
For $\delta=\beta_n$ the sequence on the right is $s_n$ itself.
For $\delta<\beta_n$ the membership follows from (i) at level
$\beta_n$. This verifies (i) for $t$.

Choose one such $t$ for each pair $(s,q)$ in (ii) and let $U^\alpha$
consist of these choices. The resulting level is countable, since
\[
 |U^\alpha|
 \le \left|\bigcup_{\gamma<\alpha}U^\gamma\right|\cdot|\mathbb Q|
 \le |\alpha|\cdot\aleph_0\cdot\aleph_0\le\aleph_0.
\]
This completes the recursion.

Put $U=\bigcup_{\alpha<\omega_1}U^\alpha$. The order is extension,
so by (i) the predecessors of $t\in U^\alpha$ are exactly
\[
 \{\langle t(\xi):\xi\le\gamma\rangle:\gamma<\alpha\}.
\]
They form a chain of order type $\alpha$. In particular,
$\treeht_U(t)=\alpha$ and $\langle 0\rangle$ is the root.
Given a node $s$ and a higher level, apply (ii) with
$q=\rho(s)+1$ to obtain an extension at that level. Applying this
to the root shows that every level is nonempty. Since each level is
countable, $U$ is an $\omega_1$-tree.

Finally, fix an injection $j:\mathbb Q\to\omega$ and set
$h_U(s)=j(\rho(s))$. Then
\[
 s<_U t\quad\Longrightarrow\quad \rho(s)<\rho(t)
 \quad\Longrightarrow\quad h_U(s)\ne h_U(t).
\]
Thus $h_U$ is injective on every chain.
\end{proof}

\Needspace{11\baselineskip}
\section{A counterexample under diamond}\label{d:sec:statement}\label{d:sec:cones}\label{d:sec:prediction}\label{d:sec:construction}\label{d:sec:subdivision}

\begin{theorem}\label{d:thm:main}
Assume $\diamondsuit_{\omega_1}$. There is a connected graph $H$ on
$\aleph_1$ vertices with the following properties.
\begin{enumerate}[label=\textup{(\roman*)}]
\item $H$ has exactly one end, and its degree is $\aleph_1$.
\item $H$ contains no $\aleph_1$-star of rays.
\item For every $\omega_1$-tree $S$ and every sparse $S$-graph $G_S$,
no subgraph of $H$ is isomorphic to a subdivision of $\Infl{G_S}$.
\end{enumerate}
\end{theorem}

We construct $H$ as a spanning subgraph of a ray inflation on a
fixed special Aronszajn tree $T$. The tree $S$ in (iii) need not be
Aronszajn.

Take $T$ and $h:T\to\omega$ as in Lemma~\ref{lem:aux-tree}. We first
construct a sparse $T$-graph $G_0$ satisfying \eqref{m:eq:star}.
For each $t\in T$ we will find a finite set
$F_t\subseteq\{v:v<_T t\}$ such that
\begin{equation}\label{d:eq:finite-crossing}
 v<_T t<_T u\text{ and }vu\in E(G_0)\quad\Longrightarrow\quad v\in F_t.
\end{equation}
We choose the ladders using the minimum rule in
\cite[Proposition~2.10(ii)]{AFM}, as in the construction in
\cite[Proposition~6.4]{GKMP}.

Fix a limit node $u$. Choose $\ell_0(u)$ among the predecessors
of $u$ so that
\[
 h(\ell_0(u))=\min\{h(w):w<_T u\}.
\]
Once $\ell_k(u)$ has been chosen, take $\ell_{k+1}(u)$ strictly
between $\ell_k(u)$ and $u$ so that
\[
 h(\ell_{k+1}(u))=\min\{h(w):\ell_k(u)<_T w<_T u\}.
\]
The predecessors of $u$ form a nonempty chain without a greatest
element, since $u$ has nonzero limit height. Thus the sets of
natural numbers in both minima are nonempty. The minimizing node
in each case is unique because $h$ is injective on this chain.

We verify that the chosen nodes are cofinal below $u$ and obtain
a bound on the indices of the edges that cross any fixed node.
If $\ell_k(u)<_T t<_T u$, then $t$ was among the nodes from which
we chose $\ell_k(u)$. This is immediate for $k=0$. For $k>0$ we
have
\[
 \ell_{k-1}(u)<_T\ell_k(u)<_T t<_T u.
\]
In either case, minimality and injectivity give
$h(\ell_k(u))<h(t)$. In particular, taking $t=\ell_{k+1}(u)$ gives
\[
 h(\ell_0(u))<h(\ell_1(u))<h(\ell_2(u))<\cdots.
\]
Since these are natural numbers, $h(\ell_k(u))\ge k$. We have proved
that whenever $v=\ell_k(u)<_T t<_T u$,
\begin{equation}\label{d:eq:label}
 k\le h(v)<h(t).
\end{equation}

Now fix any $t<_T u$ and take $k=h(t)$. If $\ell_k(u)<_T t$,
then \eqref{d:eq:label} gives $h(t)=k<h(t)$, a contradiction.
Since the predecessors of $u$ are linearly ordered, it follows
that $t\le_T\ell_{h(t)}(u)$. Thus the sequence is cofinal below $u$.

Let $G_0$ be the sparse $T$-graph with these ladders. For $t\in T$ put
\[
 F_t=\{v<_T t:h(v)<h(t)\}.
\]
The restriction of $h$ to $F_t$ is an injection into
$\{j<\omega:j<h(t)\}$, so $|F_t|\le h(t)<\omega$.
Suppose that $v<_T t<_T u$ and $vu\in E(G_0)$. The edge $vu$
cannot join a successor to its immediate predecessor, since $t$ lies
strictly between $v$ and $u$. Hence $u$ is a limit node and
$v=\ell_k(u)$ for some $k<\omega$. By \eqref{d:eq:label} we obtain
$h(v)<h(t)$, so $v\in F_t$. The same set $F_t$ works for every
$u$ above $t$, which proves \eqref{d:eq:finite-crossing}.

Write $I_0=\Infl{G_0}$ and $V=T\times\omega$.
For $\alpha<\omega_1$, let $X_\alpha=T^{<\alpha}\times\omega$.
The set $X_\alpha$ is countable since $\alpha$ and all levels of $T$
are countable. For $t\in T^\alpha$ write
\[
 Y_t=\{(u,k)\in V:t\le_T u\}.
\]
The \emph{cone} $Y_t$ at $t$ contains the horizontal ray $R_t$.
For a graph $L$ on $V$ and $W\subseteq V\setminus X_\alpha$,
the lower boundary of $W$ at level $\alpha$ is
\[
 \partial_\alpha^L W
   =\{x\in X_\alpha:\text{some }y\in W\text{ satisfies }xy\in E(L)\}.
\]
The next lemma adapts \cite[Lemmas~6.3 and~6.5]{GKMP} to spanning
subgraphs of $I_0$.

\begin{lemma}\label{d:lem:finite-boundary}
Let $\alpha<\omega_1$ and let $L$ be any spanning subgraph of $I_0$.
\begin{enumerate}[label=\textup{(\roman*)}]
\item Every nonempty connected subgraph of $L-X_\alpha$ lies in a unique
$Y_t$ with $t\in T^\alpha$.
\item For each $t\in T^\alpha$, the set
\[
 E_t=\{(v,k):v<_T t,\ k\le h(v)<h(t)\}
\]
is finite, and $\partial_\alpha^L(Y_t\setminus R_t)\subseteq E_t$.
\end{enumerate}
\end{lemma}
\begin{proof}
Each $(u,k)\in V\setminus X_\alpha$ belongs to the unique cone
$Y_{u\restrict\alpha}$. If $(u,k)$ and $(v,j)$ are adjacent in
$L-X_\alpha$, their first coordinates are comparable in $T$.
Both have height at least $\alpha$, so
\[
 u\restrict\alpha=v\restrict\alpha.
\]
Thus the map $(u,k)\mapsto u\restrict\alpha$ is constant on every
connected subgraph of $L-X_\alpha$. This proves (i).

For (ii), note that
\[
 E_t=\bigcup_{v\in F_t}\bigl(\{v\}\times\{0,\ldots,h(v)\}\bigr)
       \subseteq F_t\times\{k<\omega:k<h(t)\}.
\]
Hence $|E_t|\le h(t)^2<\omega$.
Consider an edge in $L$ from $(u,k)\in Y_t\setminus R_t$ to
$(v,j)\in X_\alpha$. Then
\[
 t<_T u,\qquad \treeht_T(v)<\alpha=\treeht_T(t).
\]
Since $u$ and $v$ are comparable, $v<_T t<_T u$. The edge is
therefore a ladder edge, so $j=k$ and $v=\ell_k(u)$.
By \eqref{d:eq:label}, $k\le h(v)<h(t)$. Consequently
$(v,j)\in E_t$.
\end{proof}

\begin{lemma}\label{d:lem:no-star}
No spanning subgraph of $I_0$ contains an $\aleph_1$-star of rays.
\end{lemma}
\begin{proof}
Suppose that a spanning subgraph $L$ of $I_0$ contains such a star,
with center $R$, leaves $R_i$ for $i<\omega_1$ and a family
$\mathcal P_i$ of connecting paths for each leaf $R_i$. For each $i$,
let $D_i$ be the subgraph formed by $R_i$ and the paths in
$\mathcal P_i$ after deleting their endpoints on $R$. Thus
\[
 V(D_i)=V(R_i)\cup\bigcup_{P\in\mathcal P_i}(V(P)\setminus V(R)).
\]
Each remaining path segment meets $R_i$, so $D_i$ is connected.
The subgraphs $D_i$ are pairwise disjoint by the definition of a
star. For each $P\in\mathcal P_i$, its endpoint on $R$ is adjacent
to a vertex of $D_i$. Since the paths in $\mathcal P_i$ are
pairwise disjoint, these endpoints are distinct. Hence
$N_L(V(D_i))\cap V(R)$ is infinite.

As in \cite[Theorem~6.6]{GKMP}, consider the ordinal
\[
 \alpha=\sup\{\treeht_T(u)+1:(u,k)\in V(R)\}.
\]
Since $R$ is countable, $\alpha<\omega_1$ and $V(R)\subseteq X_\alpha$.
Only countably many of the pairwise disjoint $D_i$ meet the
countable set $X_{\alpha+1}$. Choose $i<\omega_1$ such that
$V(D_i)\cap X_{\alpha+1}=\varnothing$.
By Lemma~\ref{d:lem:finite-boundary}(i), there is some $t\in T^\alpha$
such that $V(D_i)\subseteq Y_t$. Since $R_t\subseteq X_{\alpha+1}$,
we have $V(D_i)\subseteq Y_t\setminus R_t$. Part (ii) gives
\[
 N_L(V(D_i))\cap V(R)
 \subseteq\partial_\alpha^L(Y_t\setminus R_t)
 \subseteq E_t.
\]
This contradicts the finiteness of $E_t$.
\end{proof}

A subset of $\omega_1$ is \emph{closed} if it contains the supremum
of every strictly increasing $\omega$-sequence of its elements.
A closed unbounded subset of $\omega_1$ is a \emph{club}, and a
subset of $\omega_1$ is \emph{stationary} if it meets every club.
We shall use the fact that the intersection of two clubs is a club.
Closedness follows from the definition. To see unboundedness, let
$C_0,C_1$ be clubs and fix $\gamma<\omega_1$. Choose a strictly
increasing sequence $(\gamma_n)_{n<\omega}$ above $\gamma$ with
$\gamma_{2n}\in C_0$ and $\gamma_{2n+1}\in C_1$ for all $n<\omega$.
Both subsequences have the same supremum $\lambda$. This ordinal is
countable, and closedness gives $\lambda\in C_0\cap C_1$.
Consequently, if $E$ is stationary and $C$ is a club, then $E\cap C$
is stationary. Indeed, for any club $D$, the set $E$ meets the club
$C\cap D$.

We compare two increasing sequences of countable sets in the
following lemma, as in \cite[Lemma~3.1]{AFM}. We will use it first
to obtain colorings of the sets $X_\alpha$ from diamond and then to
compare the levels of two trees in a proposed subdivision.

\begin{lemma}\label{d:lem:club}
Let $(A_\alpha)_{\alpha<\omega_1}$ and $(B_\alpha)_{\alpha<\omega_1}$
be increasing sequences of countable sets with the same union $W$.
Suppose both sequences are continuous, that is, for each nonzero
limit $\lambda<\omega_1$,
\[
 A_\lambda=\bigcup_{\alpha<\lambda}A_\alpha,\qquad
 B_\lambda=\bigcup_{\alpha<\lambda}B_\alpha.
\]
The nonzero limit ordinals $\alpha<\omega_1$ for which
$A_\alpha=B_\alpha$ form a club.
\end{lemma}
\begin{proof}
Let $C$ be the set of ordinals in the conclusion. If
$(\alpha_n)_{n<\omega}$ is a strictly increasing sequence in $C$,
then $\lambda=\sup_{n<\omega}\alpha_n$ is a nonzero countable
limit ordinal. Since the sequence is cofinal in $\lambda$,
monotonicity and continuity give
\[
 A_\lambda=\bigcup_{n<\omega}A_{\alpha_n}
           =\bigcup_{n<\omega}B_{\alpha_n}=B_\lambda.
\]
Hence $\lambda\in C$, proving closedness.

To prove unboundedness, fix $\gamma<\omega_1$ and put
$\alpha_0=\gamma+1$. Suppose that $\alpha_n$ has been chosen.
We will choose $\alpha_{n+1}>\alpha_n$ so that
\[
 A_{\alpha_n}\subseteq B_{\alpha_{n+1}},\qquad
 B_{\alpha_n}\subseteq A_{\alpha_{n+1}}.
\]
For each $x\in A_{\alpha_n}\cup B_{\alpha_n}$, there is an index
$\xi_x<\omega_1$ with $x\in A_{\xi_x}\cap B_{\xi_x}$. Indeed,
$x\in W$ occurs in each sequence, and we may take the larger of
the two indices. Since $A_{\alpha_n}\cup B_{\alpha_n}$ is
countable, we may set
\[
 \alpha_{n+1}=
 \sup\bigl(\{\alpha_n\}\cup
     \{\xi_x:x\in A_{\alpha_n}\cup B_{\alpha_n}\}\bigr)+1
 <\omega_1.
\]
The two inclusions follow by monotonicity.

Put $\alpha=\sup_{n<\omega}\alpha_n$. This is a nonzero countable
limit ordinal above $\gamma$. By continuity and the first inclusion,
\[
 A_\alpha=\bigcup_{n<\omega}A_{\alpha_n}
 \subseteq\bigcup_{n<\omega}B_{\alpha_{n+1}}=B_\alpha.
\]
The second inclusion gives $B_\alpha\subseteq A_\alpha$. Thus
$\alpha\in C$, proving that $C$ is unbounded.
\end{proof}

Fix a sequence $(A_\alpha^\diamondsuit)_{\alpha<\omega_1}$ witnessing
$\diamondsuit_{\omega_1}$. Thus $A_\alpha^\diamondsuit\subseteq\alpha$
for each $\alpha$, and for every $A\subseteq\omega_1$ the set
\[
 \{\alpha<\omega_1:A_\alpha^\diamondsuit=A\cap\alpha\}
\]
is stationary. Since all levels of $T$ are countable and nonempty,
$|V|=|T\times\omega|=\aleph_1$. Fix a bijection $b:V\to\omega_1$.
For each nonzero limit $\alpha<\omega_1$, define a coloring
\begin{equation}\label{d:eq:predict}
 d_\alpha\colon X_\alpha\longrightarrow\{0,1\},
 \qquad
 d_\alpha(x)=
 \begin{cases}
  1&\text{if }b(x)\in A_\alpha^\diamondsuit,\\
  0&\text{otherwise}.
 \end{cases}
\end{equation}

We claim that for every coloring $c:V\to\{0,1\}$, the set of
nonzero limit ordinals $\alpha<\omega_1$ with
$d_\alpha=c\restrict X_\alpha$ is stationary. To see this, compare
the two sequences
\[
 (X_\alpha)_{\alpha<\omega_1},\qquad
 (b^{-1}[\alpha])_{\alpha<\omega_1}.
\]
Both are increasing sequences of countable sets with union $V$.
They are continuous, since at a limit $\lambda$ every ordinal below
$\lambda$ already belongs to some $\alpha<\lambda$. By
Lemma~\ref{d:lem:club}, there is a club $C_0$ of nonzero limits
$\alpha$ such that $X_\alpha=b^{-1}[\alpha]$.

Given $c$, set $A=b[\{x\in V:c(x)=1\}]$. By diamond and the
intersection property above, stationarily many $\alpha\in C_0$
satisfy $A_\alpha^\diamondsuit=A\cap\alpha$. For each such
$\alpha$ and every $x\in X_\alpha$, we have $b(x)<\alpha$, so
\[
 d_\alpha(x)=1
 \quad\Longleftrightarrow\quad b(x)\in A_\alpha^\diamondsuit
 \quad\Longleftrightarrow\quad b(x)\in A
 \quad\Longleftrightarrow\quad c(x)=1.
\]
The last equivalence uses the injectivity of $b$. Hence
$d_\alpha=c\restrict X_\alpha$ at all these ordinals, as claimed.

For each limit node $t\in T^\alpha$ and each $i\in\{0,1\}$ let
\[
 M_t^i=\{k<\omega:d_\alpha((\ell_k(t),k))=i\}.
\]
The sets $M_t^0$ and $M_t^1$ partition $\omega$, so at least one is
infinite. Put
\[
 i_t=\min\{i\in\{0,1\}:|M_t^i|=\aleph_0\},
 \qquad M_t=M_t^{i_t}.
\]
Define $H$ on $V$ to contain every horizontal edge and every
successor edge of $I_0$. At each limit node $t$, retain exactly
the ladder edges
\begin{equation}\label{d:eq:retained}
 (t,k)(\ell_k(t),k)\qquad(k\in M_t).
\end{equation}
The indices $k$ remain those of the original ladders in $I_0$.
In particular, every retained edge of index $k$ joins vertices with
second coordinate $k$. Since $M_t$ is infinite, it is unbounded in
$\omega$. Hence $\{\ell_k(t):k\in M_t\}$ is cofinal below $t$.

\begin{lemma}\label{d:lem:almost-monochromatic}
For each nonzero limit $\alpha<\omega_1$ and $t\in T^\alpha$,
\begin{equation}\label{d:eq:boundary}
 \partial_\alpha^H Y_t
 \subseteq E_t\cup\{(\ell_k(t),k):k\in M_t\}.
\end{equation}
In particular all but finitely many vertices of $\partial_\alpha^H Y_t$
have color $i_t$ under $d_\alpha$.
\end{lemma}
\begin{proof}
Let $x\in X_\alpha$ have a neighbor $y\in Y_t$ in $H$. If
$y\in Y_t\setminus R_t$, Lemma~\ref{d:lem:finite-boundary}(ii)
gives $x\in E_t$. Otherwise $y=(t,k)$ for some $k<\omega$.
Since $t$ has limit height and $x\in X_\alpha$, the edge $xy$ is
one of the ladder edges in \eqref{d:eq:retained}. Thus
\[
 k\in M_t,\qquad x=(\ell_k(t),k),\qquad d_\alpha(x)=i_t.
\]
This proves \eqref{d:eq:boundary}. Since $E_t$ is finite,
only finitely many vertices in the lower boundary can have
color different from $i_t$.
\end{proof}

We use the horizontal tails to determine the ends of $H$, as in
\cite[Lemma~6.2]{GKMP}.

\begin{lemma}\label{d:lem:tails}
For each $m<\omega$, the graph induced in $H$ by all $(t,k)$ with
$k\ge m$ is connected.
\end{lemma}
\begin{proof}
Fix $m<\omega$ and put $R_t^{\ge m}=\{(t,k):k\ge m\}$ for each $t\in T$.
Each $R_t^{\ge m}$ induces a connected subgraph of $H$. Let $K_m$
be the component of the induced graph on $\{(t,k)\in V:k\ge m\}$
containing $R_r^{\ge m}$, where $r$ is the root of $T$.
If some $R_t^{\ge m}$ is disjoint from $K_m$, take such a $t$ of
least height. If $t$ is a successor node, then
\[
 (t,m)(\pred(t),m)\in E(H).
\]
Otherwise, $t$ is a limit node, since $t\ne r$. Choose
$k\in M_t$ with $k\ge m$. By \eqref{d:eq:retained},
\[
 (t,k)(\ell_k(t),k)\in E(H).
\]
In both cases the edge joins $R_t^{\ge m}$ to $R_u^{\ge m}$
for some $u<_T t$. The minimality of the height of $t$ implies
$R_u^{\ge m}\subseteq V(K_m)$, a contradiction. Thus $K_m$ contains
every $R_t^{\ge m}$. These tails exhaust the induced graph.
\end{proof}

\begin{proposition}\label{d:prop:end}
The graph $H$ is connected and has exactly one end. This end has degree
$\aleph_1$. The graph $H$ contains no $\aleph_1$-star of rays.
\end{proposition}
\begin{proof}
Lemma~\ref{d:lem:tails} with $m=0$ gives connectedness.
For a finite $Z\subseteq V$, choose $m<\omega$ greater than every
second coordinate of a vertex in $Z$. Let $B$ be the finite set
of first coordinates of vertices in $Z$. The graph on vertices with
second coordinate at least $m$ avoids $Z$ and is connected by
Lemma~\ref{d:lem:tails}. Thus one component $K$ of $H-Z$ contains
all tails $R_t^{\ge m}$. If $t\notin B$, then $R_t$ is disjoint
from $Z$ and connected, so $V(R_t)\subseteq V(K)$. Consequently
\[
 (V\setminus Z)\setminus V(K)
 \subseteq\{(t,k):t\in B,\ k<m\}.
\]
Therefore $|V\setminus V(K)|\le |Z|+|B|m<\omega$.
Every ray has a tail in $K$. Since this holds for every finite $Z$,
all rays of $H$ belong to one end. The $\aleph_1$ horizontal rays
$R_t$, for $t\in T$, are pairwise disjoint, so the end has degree
at least $\aleph_1$. Its degree is at most $|V|=\aleph_1$.
The exclusion of stars follows from Lemma~\ref{d:lem:no-star},
since $H$ is a spanning subgraph of $I_0$.
\end{proof}

The following lemma associates a coloring to any subdivision of
a ray inflation in a spanning subgraph of $I_0$. At each level
in a suitable club, one cone has infinitely many lower boundary
vertices of each color.

\begin{lemma}\label{d:lem:two-colors}
Let $L$ be a spanning subgraph of $I_0$. Suppose $L$ contains a
subdivision of $\Infl{G_S}$ for some sparse graph $G_S$ on an
$\omega_1$-tree $S$. There are a coloring $c\colon V\to\{0,1\}$ and
a club $C$ of nonzero limit ordinals such that, for every
$\alpha\in C$, some $t\in T^\alpha$ has infinitely many vertices
of each color in $\partial_\alpha^L Y_t$.
\end{lemma}
\begin{proof}
Fix a subdivision $J$ of $\Infl{G_S}$ in $L$, and write $x_{s,n}$
for the image of $(s,n)\in S\times\omega$. Let $Q_{s,n}$ be the
path replacing the horizontal edge $(s,n)(s,n+1)$. By the
definition of a subdivision, the paths $Q_{s,n}$ and $Q_{s,m}$
intersect only at $x_{s,n+1}$ when $m=n+1$, and are disjoint
when $m>n+1$. Therefore
\[
 Q_s=\bigcup_{n<\omega}Q_{s,n}
\]
is a ray containing $x_{s,0},x_{s,1},\ldots$ in this order.
For distinct $s,s'\in S$, the paths $Q_{s,n}$ and $Q_{s',m}$ have
no common vertices, so the rays $Q_s$ and $Q_{s'}$ are disjoint.

For each limit node $s$ and each $n<\omega$, let $P_{s,n}$ be the
path replacing the ladder edge
\[
 (s,n)(\ell_n^S(s),n),
\]
where $\ell_n^S(s)$ is the $n$th entry of the ladder at $s$ in $G_S$.
Consider $P_{s,n}$ as a path from $x_{s,n}$ to $x_{\ell_n^S(s),n}$.

We shall color every vertex of $P_{s,n}$ according to the parity
of $n$. The first vertex of this path in a set $X_\alpha$, if it exists,
will therefore have color $n\bmod 2$. The assignment is possible
because for any two limit nodes $s,r$, possibly equal, and any
$n\ne m$, we have
\[
 V(P_{s,n})\cap V(P_{r,m})=\varnothing.
\]
Indeed, the corresponding ladder edges of $\Infl{G_S}$ have four
distinct endpoints. Both endpoints of one edge have second coordinate
$n$ and both endpoints of the other have second coordinate $m$. Their images
in the subdivision are therefore distinct. The interiors of the two
replacement paths are disjoint and avoid all original vertices.

Let $O$ be the union of the vertex sets of the paths with odd index,
\[
 O=\bigcup_{\substack{s\in S\\s\text{ a limit node}}}
       \ \bigcup_{j<\omega}V(P_{s,2j+1}).
\]
Define $c:V\to\{0,1\}$ to be the characteristic function of $O$.
Every path of odd index lies in $O$ by definition. Every path of
even index is disjoint from every path of odd index by the preceding
argument. Thus
\begin{equation}\label{d:eq:parity}
 c(w)=n\bmod 2\qquad
 (s\text{ a limit node},\ n<\omega,\ w\in V(P_{s,n})).
\end{equation}

Next we compare the horizontal rays of the subdivision with the
levels of $T$. Let
\[
 W=\bigcup_{s\in S}V(Q_s).
\]
For $\alpha<\omega_1$, consider the two subsets of $W$ given by
\[
 W\cap X_\alpha,\qquad
 \bigcup_{r\in S^{<\alpha}}V(Q_r).
\]
The first is countable since $X_\alpha$ is countable. The second is
a union of countably many countable sets, since $S$ has countable
levels and $\alpha$ is countable. Both sequences are increasing and
continuous. Indeed, at a nonzero limit $\lambda$, the levels below
$\lambda$ in either tree are the union of the levels below $\alpha$
as $\alpha$ ranges over the ordinals below $\lambda$. Each sequence
has union $W$. By Lemma~\ref{d:lem:club} there is a club $C$ of
nonzero limit ordinals such that
\[
 W\cap X_\alpha=\bigcup_{r\in S^{<\alpha}}V(Q_r)
 \qquad(\alpha\in C).
\]

Fix $\alpha\in C$. If $r\in S^{<\alpha}$, this equality gives
$V(Q_r)\subseteq X_\alpha$. If $s\in S^\alpha$, the ray $Q_s$
is disjoint from every ray on the right, since the horizontal rays
of the subdivision are pairwise disjoint. As $V(Q_s)\subseteq W$,
this implies that $Q_s$ is disjoint from $X_\alpha$. In particular,
\begin{equation}\label{d:eq:cuts}
 \begin{aligned}
 r\in S^{<\alpha} &\quad\Longrightarrow\quad
                    x_{r,n}\in X_\alpha\quad(n<\omega),\\
 s\in S^\alpha &\quad\Longrightarrow\quad
                    V(Q_s)\cap X_\alpha=\varnothing .
 \end{aligned}
\end{equation}

Choose $s\in S^\alpha$. By \eqref{d:eq:cuts} and
Lemma~\ref{d:lem:finite-boundary}(i), $Q_s$ lies in a single cone
$Y_t$ with $t\in T^\alpha$. Since $\alpha$ is a nonzero limit,
the node $s$ has a ladder. For each $n<\omega$, write
$P_{s,n}=(p_{n,0},\ldots,p_{n,m_n})$ with $m_n\ge 1$.
The endpoints satisfy
\[
 p_{n,0}=x_{s,n}\in V(Q_s)\subseteq Y_t,\qquad
 p_{n,m_n}=x_{\ell_n^S(s),n}\in X_\alpha.
\]
The last inclusion follows from \eqref{d:eq:cuts} and
$\ell_n^S(s)<_S s$.

Let $j_n$ be the least $j\le m_n$ with $p_{n,j}\in X_\alpha$ and
set $w_n=p_{n,j_n}$. Then $1\le j_n\le m_n$. The segment of $P_{s,n}$
from $p_{n,0}$ to $p_{n,j_n-1}$ is disjoint from $X_\alpha$ and meets
$Q_s$ at $p_{n,0}$. Hence the union of this segment with $Q_s$
is connected and disjoint from $X_\alpha$. By
Lemma~\ref{d:lem:finite-boundary}(i), it is contained in $Y_t$.
In particular,
\[
 p_{n,j_n-1}\in Y_t,\qquad w_n\in X_\alpha,
 \qquad p_{n,j_n-1}w_n\in E(L).
\]
Consequently $w_n\in\partial_\alpha^L Y_t$. Applying
\eqref{d:eq:parity} to this vertex gives
\[
 c(w_n)=n\bmod 2.
\]
For $n\ne m$, the paths $P_{s,n}$ and $P_{s,m}$ are disjoint.
Since $w_n\in V(P_{s,n})$ and $w_m\in V(P_{s,m})$, we have
$w_n\ne w_m$.
It follows that
\[
 \begin{aligned}
 \{w_{2j}:j<\omega\}&\subseteq\partial_\alpha^L Y_t\cap c^{-1}[\{0\}],\\
 \{w_{2j+1}:j<\omega\}&\subseteq\partial_\alpha^L Y_t\cap c^{-1}[\{1\}].
 \end{aligned}
\]
Both sets on the left are infinite. Since $\alpha\in C$ was arbitrary,
this proves the lemma.
\end{proof}

\begin{proof}[Proof of Theorem~\ref{d:thm:main}]
The graph $H$ has vertex set $T\times\omega$ of size $\aleph_1$.
It is connected and satisfies (i) and (ii) by
Proposition~\ref{d:prop:end}.

Suppose $H$ contains a subdivision as in (iii). Apply
Lemma~\ref{d:lem:two-colors} to $L=H$ to obtain a coloring $c$
and a club $C$ of nonzero limit ordinals. By the property of
the colorings in \eqref{d:eq:predict}, the set of nonzero limits
$\alpha$ with $d_\alpha=c\restrict X_\alpha$ is stationary. It
therefore meets $C$. Fix $\alpha$ in this intersection.

Since $\alpha\in C$, there is $t\in T^\alpha$ such that
$\partial_\alpha^H Y_t$ has infinitely many vertices of each color
under $c$. The entire boundary lies in $X_\alpha$, where $d_\alpha$
agrees with $c$. Thus it has infinitely many vertices of each color
under $d_\alpha$ as well. On the other hand,
Lemma~\ref{d:lem:almost-monochromatic} implies that
\[
 \partial_\alpha^H Y_t\cap d_\alpha^{-1}[\{1-i_t\}]\subseteq E_t,
 \qquad |E_t|<\omega.
\]
This contradiction proves (iii).
\end{proof}

\section{Components and paths for the positive result}\label{m:sec:statement}\label{m:sec:cuts}\label{m:sec:layers}

For the positive result we use the ray inflation of
\cite[Definition~6.1]{GKMP}, with a special Aronszajn tree and a sparse
graph satisfying \eqref{m:eq:star}, as in \cite[Theorem~6.6]{GKMP}.
The following theorem proves $\Phi$ under $\mathfrak p>\aleph_1$.

\begin{theorem}\label{m:thm:main}
Assume $\mathfrak p>\aleph_1$. Let $\eps$ be an end of degree $\aleph_1$ in a graph $G$.
If $\eps$ contains no $\aleph_1$-star of rays, then there are a special
Aronszajn tree $S$ and a sparse $S$-graph $A$ satisfying
\eqref{m:eq:star} such that $G$ contains a subdivision of $\Infl A$
all of whose rays represent $\eps$.
\end{theorem}

Throughout this section, let $\eps$ be an end of degree $\aleph_1$
in $G$ and suppose that $\eps$ contains no $\aleph_1$-star of rays.
We construct pairwise disjoint countable sets $B_\alpha\subseteq V(G)$
for $\alpha<\omega_1$. The tree $S$ is obtained from components
of $G-\bigcup_{\gamma\le\alpha}B_\gamma$ containing $\aleph_1$ disjoint rays
of $\eps$, together with the special tree in Lemma~\ref{lem:aux-tree}.
For each $s\in S^\alpha$ we obtain an infinite set $M_s\subseteq B_\alpha$
from which to choose the images of the vertices $(s,n)$. We also establish
the existence of paths joining the images of the endpoints of horizontal,
successor and ladder edges. The constructions in this section use
only ZFC.

We identify each component with its vertex set. For $W\subseteq V(G)$,
an $\eps$--$W$ \emph{comb} consists of a ray
$R\in\eps$, called the \emph{spine}, and infinitely many pairwise
disjoint paths $P$ with one endpoint in $V(R)$ and one in $W$.
We require
\[
 V(R)\cap W=\varnothing,\qquad
 P^\circ\cap(V(R)\cup W)=\varnothing.
\]
The endpoint of each path in $W$ is a \emph{tooth}. The \emph{interior}
of a comb $C$ is $V(C)\setminus W$. It contains the spine.

Suppose $Q,R\in\eps$, $V(Q)\subseteq W$ and $V(R)\cap W=\varnothing$.
We construct an $\eps$--$W$ comb with spine $R$.
Given pairwise disjoint paths $P_i$ for $i<n$, put
\[
 Z_n=\bigcup_{i<n}V(P_i).
\]
In particular, $Z_0=\varnothing$. Since $Z_n$ is finite and $R,Q\in\eps$,
both rays have tails in $K_G(\eps,Z_n)$. Take a path
$(v_0,\ldots,v_m)$ in that component joining these tails, with
$v_0\in V(R)$ and $v_m\in V(Q)$. Set
\[
 j=\min\{k\le m:v_k\in W\},\qquad
 i=\max\{k<j:v_k\in V(R)\}.
\]
Here $v_m\in W$ and $v_0\in V(R)\setminus W$, so $0\le i<j\le m$.
The path $P_n=(v_i,\ldots,v_j)$ satisfies
\[
 P_n^\circ\cap(V(R)\cup W)=\varnothing,\qquad V(P_n)\cap Z_n=\varnothing.
\]
Thus $R$ and the paths $P_n$, $n<\omega$, form the required comb.

\begin{lemma}[A consequence of {\cite[Lemma~2.1]{GKMP}}]
\label{m:lem:combs}
Let $\eps$ be an end of a graph $G$ and suppose that $\eps$
contains no $\aleph_1$-star of rays.
For every countable $W\subseteq V(G)$ there is a countable set
$Y\subseteq V(G)\setminus W$ meeting the interior of every
$\eps$--$W$ comb in $G$.
\end{lemma}

\begin{proof}
Fix a countable set $W\subseteq V(G)$. Choose a maximal family
$\mathcal C$ of $\eps$--$W$ combs with pairwise disjoint interiors.
The partially ordered set of all families with this property,
ordered by inclusion, contains the empty family. The union of
any chain also has the required property, since any two combs
in the union belong to a common member of the chain.
Thus Zorn's lemma applies.

Put
\[
 Y=\bigcup_{C\in\mathcal C}\bigl(V(C)\setminus W\bigr).
\]
Then $Y\subseteq V(G)\setminus W$. Every $\eps$--$W$ comb has
interior meeting $Y$, since otherwise we could add it to
$\mathcal C$. It remains to show that $Y$ is countable.

Suppose that $\mathcal C$ is uncountable. Choose distinct members
$C_\xi$ of $\mathcal C$ for $\xi<\omega_1$ and put
$I_\xi=V(C_\xi)\setminus W$. For
$w\in W$ put
\[
 J_w=\{\xi<\omega_1:w\text{ is a tooth of }C_\xi\},
 \qquad W'=\{w\in W:|J_w|\ge\aleph_0\}.
\]
The indices of the combs having a tooth outside $W'$ form the set
\[
 J=\bigcup_{w\in W\setminus W'}J_w.
\]
Each $J_w$ for $w\notin W'$ is finite. Since $W$ is countable,
$|J|\le\aleph_0$.
Hence $|\omega_1\setminus J|=\aleph_1$. Each remaining comb has
infinitely many distinct teeth in $W'$, so
$\aleph_0\le |W'|\le |W|\le\aleph_0$.

Every $w\in W'$ belongs to the component of $\eps$ after the
deletion of any finite set not containing $w$. More precisely,
\begin{equation}\label{m:eq:teeth}
 w\in W',\quad Z\subseteq V(G)\setminus\{w\},\quad |Z|<\aleph_0
 \quad\Longrightarrow\quad w\in K_G(\eps,Z).
\end{equation}
Indeed, the interiors of the original combs are disjoint. Thus
\[
 |\{\xi<\omega_1:I_\xi\cap Z\ne\varnothing\}|
 \le |Z|<\aleph_0\le |J_w|.
\]
Choose $\xi\in J_w$ with $I_\xi\cap Z=\varnothing$. The spine of
$C_\xi$ and its path to $w$ lie in $I_\xi\cup\{w\}\subseteq V(G)\setminus Z$.
The spine belongs to $\eps$, so the path joins $w$ to $K_G(\eps,Z)$.

We use \eqref{m:eq:teeth} to construct a ray in $\eps$ containing
$W'$. Enumerate $W'=\{w_i:i<\omega\}$ without repetition.
Start with $P_0=(w_0)$. Given a finite path $P_n$ ending at
$u\in W'$, put
\[
 i=\min\{j<\omega:w_j\notin V(P_n)\},\qquad
 v=w_i,\qquad Z=V(P_n)\setminus\{u\}.
\]
The minimum exists since $|V(P_n)|<\aleph_0=|W'|$. By
\eqref{m:eq:teeth}, $u,v\in K_G(\eps,Z)$. Choose a $u$--$v$ path
$P$ in that component. Then
\[
 V(P)\cap V(P_n)=\{u\},\qquad v\ne u.
\]
Concatenate $P_n$ and $P$ at $u$ to obtain $P_{n+1}$.
This is a path, since their only common vertex is $u$. It ends at
$v\in W'$. The length of the paths increases strictly and
$P_n$ contains $w_0,\ldots,w_n$ by induction, since at each step
we add the first $w_i$ not yet on the path.
Thus the union $Q=\bigcup_{n<\omega}P_n$ is a ray containing $W'$.
For any finite $Z\subseteq V(G)$, take a tail $Q'$ of $Q$ in $G-Z$.
Only finitely many vertices of $Q$ have been removed, so
$V(Q')\cap W'\ne\varnothing$. By \eqref{m:eq:teeth}, a vertex in
this intersection belongs to $K_G(\eps,Z)$. Since $Q'$ is connected
in $G-Z$, we have $V(Q')\subseteq K_G(\eps,Z)$. Hence $Q\in\eps$.

Let
\[
 J'=\{\xi\in\omega_1\setminus J:I_\xi\cap V(Q)=\varnothing\}.
\]
Disjointness gives
$|(\omega_1\setminus J)\setminus J'|\le |V(Q)|=\aleph_0$,
so $|J'|=\aleph_1$. For $\xi\in J'$, let $R_\xi$ be the spine of
$C_\xi$. If $P$ is a path of $C_\xi$ from $u\in V(R_\xi)$ to a tooth
$w$, then
\[
 V(P)\setminus\{w\}\subseteq I_\xi,\quad
 w\in W'\subseteq V(Q),\quad
 V(P)\cap(V(R_\xi)\cup V(Q))=\{u,w\}.
\]
For distinct $\xi,\eta\in J'$ we have
\[
 V(C_\xi)\cap V(C_\eta)\subseteq W'\subseteq V(Q),\qquad
 V(R_\xi)\subseteq I_\xi,\qquad V(R_\eta)\subseteq I_\eta.
\]
Thus no path meets another spine. Paths of different combs can meet
only at a common tooth on $Q$. Within each comb they are pairwise
disjoint. We obtain an $\aleph_1$-star in $\eps$ with center $Q$ and
leaves $R_\xi$ for $\xi\in J'$, a contradiction.

Thus $\mathcal C$ is countable. For each $C\in\mathcal C$,
the paths of $C$ have distinct endpoints on its spine. Since the
spine is countable, so is the family of these paths. Each path is
finite, so $V(C)$ is countable. Hence
\[
 |Y|\le\sum_{C\in\mathcal C}|V(C)\setminus W|
 \le|\mathcal C|\cdot\aleph_0\le\aleph_0.
\]
\end{proof}

The next lemma gives a countable set $B$ disjoint from a
countable set $X$. Part (ii) allows the replacement of paths
whose interiors avoid $X$ by paths whose interiors lie in $B$,
with both paths avoiding a prescribed finite set.

\begin{lemma}\label{m:lem:closure}
Let $\eps$ be an end of a graph $G$ and suppose that $\eps$
contains no $\aleph_1$-star of rays. Let $X\subseteq V(G)$ be countable and suppose
that $X=\varnothing$ or $X$ contains a ray of $\eps$.
There is a countable $B\subseteq V(G)\setminus X$ with the following
properties.
\begin{enumerate}[label=\textup{(\roman*)}]
\item If $X=\varnothing$, then $B$ contains a ray of $\eps$.
For each $R\in\eps$ disjoint from $X\cup B$, there is an
$\eps$--$B$ comb in $G-X$ with spine $R$.
\item Let $x,y\in X\cup B$ and $Z\in[V(G)]^{<\omega}$.
If some $x$--$y$ path $P$ in $G-Z$ satisfies $P^\circ\cap X=\varnothing$,
then some $x$--$y$ path $P'$ in $G-Z$ satisfies $(P')^\circ\subseteq B$.
\end{enumerate}
\end{lemma}

\begin{proof}
If $X=\varnothing$, choose $Q\in\eps$ and set $B^{(0)}=V(Q)$.
If $X\ne\varnothing$, let $B^{(0)}$ be the countable set given by
Lemma~\ref{m:lem:combs} for $W=X$. In either case,
$|B^{(0)}|\le\aleph_0$ and $B^{(0)}\cap X=\varnothing$.

Given $B^{(i)}$, put $W_i=X\cup B^{(i)}$. For each pair of
distinct vertices $u,v\in W_i$, consider the $u$--$v$ paths in
$G$ whose internal vertices all lie outside $W_i$. If there is
such a path, choose one. Denote the family of paths chosen at
this stage by $\mathcal P_i$ and put
\[
 B^{(i+1)}=B^{(i)}\cup\bigcup_{P\in\mathcal P_i}P^\circ.
\]
Since $X\subseteq W_i$, all vertices added at stage $i$ lie
outside $X$. If $B^{(i)}$ is countable, then so is $W_i$, and
\[
 |\mathcal P_i|\le |W_i|^2\le\aleph_0,\qquad
 |B^{(i+1)}|\le |B^{(i)}|+|\mathcal P_i|\cdot\aleph_0
 \le\aleph_0.
\]
The last estimate uses the finiteness of each path. Induction
shows that every $B^{(i)}$ is countable and disjoint from $X$.
Set
\[
 B=\bigcup_{i<\omega} B^{(i)},\qquad
 W=X\cup B=\bigcup_{i<\omega}W_i.
\]
Then $B\subseteq V(G)\setminus X$ and
$|B|\le\aleph_0\cdot\aleph_0=\aleph_0$.

We verify (ii). Let $x,y\in W$, let $Z\subseteq V(G)$ be finite,
and let $P$ be an $x$--$y$ path in $G-Z$ with
$P^\circ\cap X=\varnothing$. If $x=y$, the path of length zero
suffices. Suppose $x\ne y$. Choose $i<\omega$ such that
\[
 \{x,y\}\cup(Z\cap W)\subseteq W_i.
\]
Such an $i$ exists because the sets $W_i$ are increasing with
union $W$ and the set on the left is finite. It follows that
\[
 W_{i+1}\setminus W_i\subseteq B\setminus Z.
\]
Indeed, $X\subseteq W_i$, and every vertex of $Z$ that belongs to
$W_{i+1}$ already belongs to $W_i$.

List the vertices of $P$ that belong to $W_i$ in their order
along $P$ from $x$ to $y$ as
\[
 x=u_0,u_1,\ldots,u_k=y.
\]
For each $j<k$, the segment of $P$ from $u_j$ to $u_{j+1}$
has no internal vertex in $W_i$. Thus at stage $i$ we chose a
$u_j$--$u_{j+1}$ path $Q_j$ with
\[
 Q_j^\circ\subseteq W_{i+1}\setminus W_i\subseteq B\setminus Z.
\]
All the $u_j$ avoid $Z$ because they lie on $P$. For $0<j<k$,
we also have $u_j\notin X$ since $P^\circ\cap X=\varnothing$.
Hence $u_j\in B\setminus Z$ for every such $j$.

Concatenating $Q_0,\ldots,Q_{k-1}$ in this order gives a finite
$x$--$y$ walk in $G-Z$ whose internal vertices lie in $B$.
The paths $Q_j$ may meet away from their endpoints. Whenever
a vertex occurs twice on the walk, delete the part between the
two occurrences, retaining just one occurrence of that vertex.
This preserves the endpoints and strictly decreases the length.
After finitely many deletions we obtain an $x$--$y$ path $P'$
in $G-Z$ with $(P')^\circ\subseteq B$.

For (i), let $R\in\eps$ with $V(R)\cap(X\cup B)=\varnothing$.
If $X=\varnothing$, then $B$ contains the ray $Q$ chosen at the
initial stage. The construction before Lemma~\ref{m:lem:combs},
with $W=B$, gives an $\eps$--$B$ comb with spine $R$ in $G$.

If $X\ne\varnothing$, then $X$ contains a ray of $\eps$. The same
construction with $W=X$ gives an $\eps$--$X$ comb with spine $R$
and paths $(P_n)_{n<\omega}$. Put
\[
 I=\{n<\omega:V(P_n)\cap B^{(0)}\ne\varnothing\}.
\]
If $I$ were finite, the paths with $n\in\omega\setminus I$ and the
spine $R$ would form an $\eps$--$X$ comb with interior disjoint
from $B^{(0)}$. This contradicts the choice of $B^{(0)}$.
Hence $|I|=\aleph_0$. For each $n\in I$, write $P_n=(v_0,\ldots,v_m)$, where
$v_0\in V(R)$ and $v_m\in X$, and put
\[
 j=\min\{k\le m:v_k\in B\},\qquad P'_n=(v_0,\ldots,v_j).
\]
Since $V(P_n)\cap B^{(0)}\ne\varnothing$, $v_0\notin B$ and
$v_m\in X$, we have $0<j<m$. Thus
\[
 V(P'_n)\cap X=\varnothing,\qquad
 V(P'_n)\cap B=\{v_j\},\qquad V(P'_n)\cap V(R)=\{v_0\}.
\]
The paths $P'_n$ remain pairwise disjoint since $V(P'_n)\subseteq V(P_n)$.
They form the required comb with $R$ in $G-X$.
\end{proof}

For disjoint subsets $X,B\subseteq V(G)$ and a component
$D$ of $G-(X\cup B)$, set
\[
 M(D)=N_G(D)\cap B.
\]

\begin{lemma}\label{m:lem:neighbors}
Let $\eps$ be an end of a graph $G$ and suppose that $\eps$
contains no $\aleph_1$-star of rays. Let $X,B\subseteq V(G)$ be disjoint
countable sets. Suppose that every $R\in\eps$ disjoint from
$X\cup B$ is the spine of an $\eps$--$B$ comb in $G-X$.
Assume also that if $x,y\in X\cup B$, $Z\subseteq V(G)$ is finite,
and an $x$--$y$ path in $G-Z$ has interior disjoint from $X$,
then there is such a path in $G-Z$ with interior contained in $B$.

At most countably many components $D$ of $G-(X\cup B)$ contain
a ray of $\eps$. For each such $D$ the following hold.
\begin{enumerate}[label=\textup{(\roman*)}]
\item $M(D)$ is infinite.
\item If $Z\in[V(G)]^{<\omega}$ and $x,y\in M(D)\setminus Z$ are
distinct, then $G[B\setminus Z]$ contains an $x$--$y$ path.
\item Let $Z\in[V(G)]^{<\omega}$, $x\in M(D)\setminus Z$ and $R\in\eps$
with $V(R)\subseteq D$. Then $x$ and a tail of $R$ lie in the same
component of $G-(X\cup Z)$.
\end{enumerate}
\end{lemma}

\begin{proof}
Take $R\in\eps$ with $V(R)\subseteq D$. By hypothesis,
there is an $\eps$--$B$ comb $C$ in $G-X$ with spine $R$. Each path
of $C$ with its tooth deleted still meets $R$. Hence
$V(C)\setminus B$ is connected in $G-(X\cup B)$ and
\[
 V(R)\subseteq V(C)\setminus B\subseteq D.
\]
The last edge of each path joins its tooth to $D$. The teeth are
distinct, so
\[
 V(C)\cap B\subseteq M(D)\subseteq B,\qquad
 \aleph_0=|V(C)\cap B|\le |M(D)|\le |B|\le\aleph_0.
\]
This proves (i).

For each such $D$, choose one comb $C_D$ as above.
Lemma~\ref{m:lem:combs} with $W=B$ gives a countable set $Y$ meeting
all their interiors. Choose
\[
 y_D\in Y\cap(V(C_D)\setminus B)\subseteq Y\cap D.
\]
Distinct components are disjoint, so $D\mapsto y_D$ is an injection
into $Y$. This proves the countable bound.

For (ii), choose $u,v\in D$ with $xu,yv\in E(G)$.
Since $D$ is connected, there is a $u$--$v$ path in $D$, possibly
of length zero. Append the two edges to obtain an $x$--$y$
path $P$. Then
\[
 P^\circ\subseteq D\subseteq V(G)\setminus(X\cup B),\qquad
 V(P)\cap B=\{x,y\},\qquad V(P)\cap(Z\cap B)=\varnothing.
\]
Apply the second hypothesis to $P$ and the finite set $Z\cap B$.
We obtain an $x$--$y$ path $P'$ in $G-(Z\cap B)$ with
$(P')^\circ\subseteq B$. Then
\[
 V(P')=\{x,y\}\cup(P')^\circ\subseteq B\setminus(Z\cap B)=B\setminus Z.
\]

For (iii), use the comb $C$ with spine $R$. Choose a tail $R'$ of
$R$ in $G-Z$. For the family $\mathcal P$ of disjoint paths of $C$,
\[
 F=Z\cup(V(R)\setminus V(R')),\qquad
 |\{P\in\mathcal P:V(P)\cap F\ne\varnothing\}|
 \le |F|<\aleph_0=|\mathcal P|.
\]
Choose $P\in\mathcal P$ avoiding $F$. It joins $R'$ to a tooth
$w\in M(D)\setminus Z$. If $w=x$, take $P'=(x)$. Otherwise use
(ii) to choose an $x$--$w$ path $P'$ in $G[B\setminus Z]$. Now
\[
 x\in V(P'),\quad w\in V(P')\cap V(P),\quad
 V(P)\cap V(R')\ne\varnothing.
\]
All three subgraphs lie in $G-(X\cup Z)$, so their union is connected
there.
\end{proof}

Fix a family $\mathcal R$ of $\aleph_1$ pairwise disjoint rays
of $\eps$. Such a family exists since $\eps$ has degree $\aleph_1$.
The construction uses the same family at every level of the tree.
For $D\subseteq V(G)$, put
\[
 \mathcal R(D)=\{R\in\mathcal R:V(R)\subseteq D\}.
\]
For any countable $X\subseteq V(G)$, disjointness gives
\[
 |\{R\in\mathcal R:V(R)\cap X\ne\varnothing\}|
 \le |X|\le\aleph_0.
\]
Indeed, choosing for each such ray a vertex of its intersection
with $X$ gives an injection into $X$.

We recursively construct the sets $X_\alpha$ and $B_\alpha$ for
$\alpha<\omega_1$. Put $X_0=\varnothing$. Whenever $X_\alpha$ has
been defined, apply Lemma~\ref{m:lem:closure} to $X_\alpha$ to obtain
$B_\alpha$ and put $X_{\alpha+1}=X_\alpha\cup B_\alpha$.
At a nonzero limit ordinal $\lambda<\omega_1$, put
\[
 X_\lambda=\bigcup_{\alpha<\lambda}X_\alpha.
\]
At successor and limit stages, respectively,
\[
 \begin{aligned}
 |X_{\alpha+1}|&\le |X_\alpha|+|B_\alpha|\le\aleph_0,\\
 |X_\lambda|&=\left|\bigcup_{\alpha<\lambda}X_\alpha\right|
             \le|\lambda|\cdot\aleph_0\le\aleph_0.
 \end{aligned}
\]
For $\alpha>0$, $B_0\subseteq X_\alpha$ contains a ray of $\eps$.
This verifies the hypotheses of the lemma at each step. The recursion
gives
\[
 X_\alpha=\bigcup_{\gamma<\alpha}B_\gamma,\qquad
 B_\alpha\cap X_\alpha=\varnothing,\qquad
 B_\gamma\cap B_\alpha=\varnothing\quad(\gamma<\alpha).
\]

Only countably many members of $\mathcal R$ meet $X_1$.
Each remaining ray is connected in $G-X_1$, so it lies in
a unique component of this graph. By Lemma~\ref{m:lem:neighbors}
with $X=X_0$ and $B=B_0$, at most countably many components of
$G-X_1$ contain a ray of $\eps$. Thus some component $D_0$ satisfies
\[
 |\mathcal R(D_0)|=\aleph_1.
\]
Otherwise the rays of $\mathcal R$ disjoint from $X_1$ would form
a countable union of countable sets.

For each $\alpha<\omega_1$ let $\mathcal D_\alpha$ be the family
of all components $D$ of $G-X_{\alpha+1}$ such that
\[
 D\subseteq D_0,\qquad |\mathcal R(D)|=\aleph_1.
\]
Since $D_0$ is a component of $G-X_1$, we have
$\mathcal D_0=\{D_0\}$. Every member of $\mathcal D_\alpha$
contains a ray of $\eps$, so Lemma~\ref{m:lem:neighbors}
with $X=X_\alpha$ and $B=B_\alpha$ gives
$|\mathcal D_\alpha|\le\aleph_0$.

We claim that each $D\in\mathcal D_\alpha$ contains a member
of $\mathcal D_\lambda$ whenever $\alpha<\lambda<\omega_1$.
Since $X_{\lambda+1}$ is countable, we have
\[
 \bigl|\{R\in\mathcal R(D):V(R)\cap X_{\lambda+1}=\varnothing\}\bigr|
 =\aleph_1.
\]
Each of these rays lies in a component $D'$ of $G-X_{\lambda+1}$.
As $X_{\alpha+1}\subseteq X_{\lambda+1}$, this component is connected
in $G-X_{\alpha+1}$. It meets $D$ in at least the given ray, so
$D'\subseteq D$. Lemma~\ref{m:lem:neighbors} with $X=X_\lambda$
and $B=B_\lambda$ shows that there are at most countably many
such components. If each contained only countably many of these
rays, their union would contain at most countably many of them.
Hence one such component $D'$ satisfies
\[
 D'\subseteq D\subseteq D_0,\qquad
 |\mathcal R(D')|=\aleph_1.
\]
This gives $D'\in\mathcal D_\lambda$. In particular, taking
$D=D_0$ shows that every $\mathcal D_\lambda$ is nonempty.

To describe the predecessors in $S$, fix
$D\in\mathcal D_\alpha$ and $\gamma\le\alpha$. Since
$X_{\gamma+1}\subseteq X_{\alpha+1}$, there is a unique component
$D\restrict\gamma$ of $G-X_{\gamma+1}$ containing $D$.
This component is connected in $G-X_1$ and meets $D_0$.
Consequently
\[
 D\subseteq D\restrict\gamma\subseteq D_0,\qquad
 \mathcal R(D)\subseteq\mathcal R(D\restrict\gamma).
\]
Thus $D\restrict\gamma\in\mathcal D_\gamma$. In particular,
$D\restrict\alpha=D$ and $D\restrict 0=D_0$. If $\eta<\gamma$,
then $D\restrict\gamma$ is connected in $G-X_{\eta+1}$ and
contains $D$, so $D\restrict\gamma\subseteq D\restrict\eta$.

Take the special tree $U$ and the map $h_U:U\to\omega$ from
Lemma~\ref{lem:aux-tree}. The second coordinate will ensure
that $S$ is special. Put
\[
 S^\alpha=\mathcal D_\alpha\times U^\alpha,\qquad
 S=\bigcup_{\alpha<\omega_1}S^\alpha.
\]
The sets $S^\alpha$ are disjoint since the levels of $U$ are
disjoint. For $(D,u),(D',u')\in S$, define
\[
 (D,u)<_S(D',u')\quad\Longleftrightarrow\quad
 D'\subseteq D\ \text{ and }\ u<_U u'.
\]
This is a strict partial order by transitivity of inclusion and
of $<_U$ and by irreflexivity of $<_U$. Its least element is
$(D_0,u_0)$, where $u_0$ is the root of $U$.

Fix $s=(D,u)\in S^\alpha$. At each $\gamma<\alpha$, the node
\[
 s\restrict\gamma=(D\restrict\gamma,u\restrict\gamma)
\]
lies in $S^\gamma$ and precedes $s$. It is the only such node
since $D\restrict\gamma$ is the unique component of
$G-X_{\gamma+1}$ containing $D$, and $u\restrict\gamma$ is the
unique predecessor of $u$ at level $\gamma$. Every predecessor
of $s$ occurs in this way, since its second coordinate precedes
$u$. For $\eta<\gamma<\alpha$ we have
\[
 D\restrict\gamma\subseteq D\restrict\eta,\qquad
 u\restrict\eta<_U u\restrict\gamma.
\]
Thus $s\restrict\eta<_S s\restrict\gamma$. The predecessors of
$s$ have order type $\alpha$, so the sets $S^\alpha$ are exactly
the levels of $S$. Moreover,
\[
 1\le |S^\alpha|=|\mathcal D_\alpha|\cdot |U^\alpha|
 \le\aleph_0\cdot\aleph_0=\aleph_0.
\]
Hence $S$ is an $\omega_1$-tree. Given $(D,u)\in S^\alpha$
and $\alpha<\lambda<\omega_1$, choose $D'\in\mathcal D_\lambda$
with $D'\subseteq D$ and $u'\in U^\lambda$ with $u<_U u'$.
By the definition of the order, $(D',u')$ extends $(D,u)$.
This proves that every node of $S$ has an extension at each
higher level.
Finally set $h:S\to\omega$ by $h(D,u)=h_U(u)$. We have
\[
 (D,u)<_S(D',u')\ \Longrightarrow\ u<_U u'\
 \Longrightarrow\ h(D,u)=h_U(u)\ne h_U(u')=h(D',u').
\]
Hence $S$ is a special Aronszajn tree.

For $s=(D,u)\in S^\alpha$ put
\[
 D_s=D,\qquad M_s=N_G(D_s)\cap B_\alpha.
\]
We will choose the image of $(s,n)$ in $M_s$.
The sets $X_\alpha,B_\alpha$ satisfy the hypotheses of
Lemma~\ref{m:lem:neighbors}. By parts (i) and (ii), $|M_s|=\aleph_0$,
and for every finite $Z\subseteq V(G)$ any two distinct vertices
of $M_s\setminus Z$ can be joined in $G[B_\alpha\setminus Z]$.
Moreover, take a ray $R\in\eps$ contained in $D_s$. Part (iii)
shows that each $x\in M_s\setminus Z$ belongs to a component
of $G-(X_\alpha\cup Z)$ containing a tail of $R$. As this
component is contained in $K_G(\eps,Z)$, we have
\begin{equation}\label{m:eq:end}
 Z\in[V(G)]^{<\omega},\qquad x\in M_s\setminus Z
 \quad\Longrightarrow\quad x\in K_G(\eps,Z).
\end{equation}
The sets $M_s$ for distinct nodes on the same level need not be
distinct. Each $M_s$ is infinite, so an image can be chosen in
$M_s$ outside any prescribed finite set of vertices.

\begin{lemma}\label{m:lem:descent}
Let $s\in S^\alpha$, $Z\in[V(G)]^{<\omega}$ and $x\in M_s\setminus Z$.
\begin{enumerate}[label=\textup{(\roman*)}]
\item For each $\beta<\alpha$ there are an ordinal
$\delta\in[\beta,\alpha)$, a vertex $w\in M_{s\restrict\delta}$
and an $x$--$w$ path $P$ in $G-Z$ with $V(P)\setminus\{w\}\subseteq B_\alpha$.
\item If $\alpha=\gamma+1$, then for each $y\in M_{\pred(s)}\setminus Z$
there is an $x$--$y$ path in $G[(B_\gamma\cup B_{\gamma+1})\setminus Z]$.
\end{enumerate}
\end{lemma}

\begin{proof}
For (i), take $R\in\eps$ in $D_s$. We have
\[
 V(R)\subseteq D_s\subseteq D_{s\restrict\beta},\qquad
 |Z|<\aleph_0=|M_{s\restrict\beta}|.
\]
Choose $z\in M_{s\restrict\beta}\setminus Z$. By
Lemma~\ref{m:lem:neighbors}(iii), $x$ and a tail of $R$ lie in
one component of $G-(X_\alpha\cup Z)$. By the same lemma, $z$ and a
tail of $R$ lie in one component of $G-(X_\beta\cup Z)$.
The two tails meet and
\[
 X_\beta\subseteq X_\alpha,\qquad
 G-(X_\alpha\cup Z)\subseteq G-(X_\beta\cup Z).
\]
Thus there is an $x$--$z$ path $(v_0,\ldots,v_m)$ in
$G-(X_\beta\cup Z)$. Set
\[
 j=\min\{i\le m:v_i\in X_\alpha\},\qquad w=v_j.
\]
Here $v_0=x\in B_\alpha$ and $v_m=z\in B_\beta\subseteq X_\alpha$,
so $1\le j\le m$. Since
\[
 w\in X_\alpha\setminus X_\beta=\bigcup_{\beta\le\delta<\alpha}B_\delta,
\]
there is a unique $\delta\in[\beta,\alpha)$ with $w\in B_\delta$.
The segment $(v_0,\ldots,v_j)$ avoids $Z$, has both endpoints in
$X_\alpha\cup B_\alpha$ and has no internal vertex in $X_\alpha$.
Lemma~\ref{m:lem:closure}(ii) gives an $x$--$w$ path $P$ in $G-Z$
with $P^\circ\subseteq B_\alpha$. Hence
\[
 V(P)\setminus\{w\}=\{x\}\cup P^\circ\subseteq B_\alpha,\qquad
 B_\alpha\cap X_{\delta+1}=\varnothing
 \quad(\delta+1\le\alpha).
\]

Choose $u\in D_s$ adjacent to $x$, using $x\in M_s$. The segment
of $P$ before $w$ is connected, contains $x$ and avoids $X_{\delta+1}$.
Also $D_s\cap X_{\delta+1}=\varnothing$. The edge $xu$ therefore gives
\[
 V(P)\setminus\{w\}\subseteq D_{s\restrict\delta}.
\]
Its last edge therefore shows that
\[
 w\in N_G(D_{s\restrict\delta})\cap B_\delta=M_{s\restrict\delta}.
\]
If $P=(x,w)$, the segment before $w$ consists of the single
vertex $x$, and the argument still applies.

For (ii), apply (i) with $\beta=\gamma$. We obtain
$\gamma\le\delta<\gamma+1$, so $\delta=\gamma$ and
$w\in M_{\pred(s)}\setminus Z$. If $w=y$, use $P$. Otherwise choose
a $w$--$y$ path $P'$ in $G[B_\gamma\setminus Z]$ by
Lemma~\ref{m:lem:neighbors}(ii). Since
\[
 V(P)\setminus\{w\}\subseteq B_{\gamma+1},\quad
 V(P')\subseteq B_\gamma,\quad B_{\gamma+1}\cap B_\gamma=\varnothing,
\]
we have $V(P)\cap V(P')=\{w\}$. Concatenation gives an $x$--$y$
path in $G[(B_\gamma\cup B_{\gamma+1})\setminus Z]$.
\end{proof}

At a limit level $\alpha$, Lemma~\ref{m:lem:descent}(i) allows
us to choose a lower endpoint of a ladder edge at a height above
any prescribed ordinal below $\alpha$. In the next section we
restrict the sets of possible lower endpoints so that the finite
boundary condition holds for every choice of ladders from these sets.

\section{Pseudointersections and the subdivision}\label{m:sec:forcing}\label{m:sec:dense}

Assume $\mathfrak p>\aleph_1$. We use the tree $S$, the function
$h:S\to\omega$, and the sets $B_\alpha$ and $M_s$ constructed in the
preceding section. Write $<$ for $<_S$ and $\treeht$ for $\treeht_S$.
The tree has height $\omega_1$ with nonempty countable levels, so
\[
 \aleph_1\le |S|\le\aleph_1\cdot\aleph_0=\aleph_1.
\]
We use pseudointersections first to obtain a common bound on the lower
endpoints of ladder edges and then to construct a coloring of
$\bigcup_{\alpha<\omega_1} B_\alpha$ that determines the original
vertices and the paths of the subdivision. The bound restricts the
possible entries of the ladders so that every choice of ladders from
the prescribed sets satisfies \eqref{m:eq:star}, while preserving the
conclusion of Lemma~\ref{m:lem:descent}(i) for limit nodes.

We use the following consequence of $\mathfrak p>\aleph_1$. Given
a family $(g_s)_{s\in I}$ of functions from $\omega$ to $\omega$
with $|I|\le\aleph_1$, there is a function $g:\omega\to\omega$
such that, for every $s\in I$, there is an $N_s<\omega$ with
\[
 g_s(i)\le g(i)\qquad(i\ge N_s).
\]
To prove this, replace each $g_s(i)$ by
$\max\{g_s(j):j\le i\}$. The resulting functions are nondecreasing,
so we may assume that all the $g_s$ are nondecreasing. Consider the
following subsets of the countably infinite set $\omega\times\omega$.
\[
 A_s=\{(i,j):j\ge g_s(i)\}\quad(s\in I),\qquad
 C_m=\{(i,j):i\ge m\}\quad(m<\omega).
\]
Every finite intersection of these sets is infinite. For example,
given finitely many $A_s$ and $C_m$, take $i$ at least as large as all
of the specified $m$ and take any $j$ at least as large as the finitely
many specified values $g_s(i)$. There are infinitely many such $j$.
There are at most $\aleph_1$ sets in the family, so
$\mathfrak p>\aleph_1$ gives an infinite set
$L\subseteq\omega\times\omega$ which is almost contained in each
$A_s$ and each $C_m$. For each $i<\omega$, choose
$(k_i,j_i)\in L$ with $k_i\ge i$ and put $g(i)=j_i$.
Such a pair exists because $L\subseteq^* C_i$. Fix $s\in I$.
The set $L\setminus A_s$ is finite. Choose $N_s$ greater than the first
coordinate of every pair in this finite set. If the set is empty,
we may take $N_s=0$. Then for each $i\ge N_s$,
\[
 k_i\ge i\ge N_s,\qquad (k_i,j_i)\in L\cap A_s.
\]
Since $g_s$ is nondecreasing, we have
\[
 g_s(i)\le g_s(k_i)\le j_i=g(i).
\]
Thus $g$ eventually dominates every $g_s$.

\begin{lemma}\label{lem:p-ladder-bound}
Assume $\mathfrak p>\aleph_1$. There is a family of sets $A_s$,
indexed by the limit nodes $s$ of $S$, with
$A_s\subseteq\{t\in S:t<s\}$ for every such $s$ and with the
following properties.
\begin{enumerate}[label=\textup{(\roman*)}]
\item For every limit node $s\in S^\alpha$, every $\beta<\alpha$, every finite set
$Z\subseteq V(G)$ and every $x\in M_s\setminus Z$, there are
$t\in A_s$ of height greater than $\beta$, a vertex $w\in M_t$ and
an $x$--$w$ path $P$ in $G-Z$ with
$V(P)\setminus\{w\}\subseteq B_\alpha$.
\item For each $v\in S$ there is a finite set $F_v$ of predecessors of
$v$ such that, whenever $s$ is a limit node and $t\in A_s$ satisfies
$t<v<s$, we have $t\in F_v$.
\end{enumerate}
\end{lemma}

\begin{proof}
Fix a limit node $s\in S^\alpha$. We enumerate all triples
$(x,Z,\beta)$ such that
\[
 Z\in[X_{\alpha+1}]^{<\omega},\qquad
 x\in M_s\setminus Z,\qquad \beta<\alpha.
\]
The set of these triples is countable because $X_{\alpha+1}$ is
countable, $M_s\subseteq X_{\alpha+1}$, and $\alpha<\omega_1$.
Write this enumeration as $(x_{s,k},Z_{s,k},\beta_{s,k})_{k<\omega}$.

For each $i<\omega$, the set
\[
 T_{s,i}=\{v\in S:v<s\text{ and }h(v)\le i\}
\]
is finite. Indeed, the predecessors of $s$ form a chain, and $h$ is
injective on this chain. For each $k\le i$, choose an ordinal
$\xi_{s,i,k}<\alpha$ greater than $\beta_{s,k}$ and the heights of
all the nodes in $T_{s,i}$. This is possible because the set of
these ordinals is finite and $\alpha$ is a limit ordinal. Apply
Lemma~\ref{m:lem:descent}(i) to $s$, $x_{s,k}$, $Z_{s,k}$
and $\xi_{s,i,k}$. We obtain a predecessor $t_{s,i,k}$ of $s$,
a vertex $w_{s,i,k}\in M_{t_{s,i,k}}$, and an
$x_{s,k}$--$w_{s,i,k}$ path $P_{s,i,k}$ satisfying
\[
 \begin{split}
  &\treeht(t_{s,i,k})\ge\xi_{s,i,k}>\beta_{s,k},\\
  &V(P_{s,i,k})\cap Z_{s,k}=\varnothing,\\
  &V(P_{s,i,k})\setminus\{w_{s,i,k}\}\subseteq B_\alpha.
 \end{split}
\]
Furthermore, each predecessor $v$ of $s$ with $h(v)\le i$ has
$\treeht(v)<\xi_{s,i,k}\le\treeht(t_{s,i,k})$. Both $v$ and
$t_{s,i,k}$ lie on the chain of predecessors of $s$. Consequently
$v<t_{s,i,k}$.

Define
\[
 g_s(i)=\max\{h(t_{s,i,k}): k\le i\}.
\]
This defines $g_s$ for every limit node $s$ of $S$. There are at most
$\aleph_1$ such nodes. By the consequence of
$\mathfrak p>\aleph_1$ proved above, choose $g:\omega\to\omega$
such that for each limit node $s$ there is an $N_s<\omega$ with
$g_s(i)\le g(i)$ for every $i\ge N_s$.

For a limit node $s$, put
\[
 A_s=\{t<s:\exists i<\omega\,
        [h(t)\le g(i)\ \wedge\ (\forall v<s)(h(v)\le i\Longrightarrow v<t)]\}.
\]
We verify (i). Fix $\beta$, $Z$ and $x$ as in (i). Choose $k<\omega$
such that $(x_{s,k},Z_{s,k},\beta_{s,k})
=(x,Z\cap X_{\alpha+1},\beta)$ and take $i\ge\max\{k,N_s\}$.
Then $h(t_{s,i,k})\le g_s(i)\le g(i)$ and
$v<t_{s,i,k}$ for all predecessors $v$ of $s$ with $h(v)\le i$.
Hence $t_{s,i,k}\in A_s$. Its height is greater than $\beta$.
The vertex $w_{s,i,k}$ belongs to $M_{t_{s,i,k}}$, which is contained
in $X_{\alpha+1}$, and all other vertices of $P_{s,i,k}$ belong
to $B_\alpha\subseteq X_{\alpha+1}$. Since the path avoids
$Z\cap X_{\alpha+1}$, it avoids all of $Z$. This gives (i).

For (ii), fix $v\in S$ and set
\[
 K_v=\max\bigl(\{0\}\cup\{g(i):i<h(v)\}\bigr),\qquad
 F_v=\{t\in S:t<v\text{ and }h(t)\le K_v\}.
\]
Because $h$ is injective on the chain of predecessors of $v$, the set
$F_v$ has at most $K_v+1$ members. Suppose $s$ is a limit node and
$t\in A_s$ satisfies $t<v<s$. By the definition of $A_s$, take
$i<\omega$ with $h(t)\le g(i)$ such that all predecessors $u$ of
$s$ with $h(u)\le i$ satisfy $u<t$. If $h(v)\le i$, then this
last property gives $v<t$, contradicting $t<v$. Therefore $i<h(v)$
and
\[
 h(t)\le g(i)\le K_v.
\]
Since $t<v$, this is exactly the requirement $t\in F_v$.
\end{proof}

The following coloring lemma follows from the combinatorial argument
for Bell's theorem \cite{Bell,Schilhan}. We give a direct proof
from $\mathfrak p>\aleph_1$.

\begin{lemma}\label{lem:p-coloring}
Assume $\mathfrak p>\aleph_1$. Let $W$ be a set of cardinality at most
$\aleph_1$, and let $\mathcal D$ be a family of at most $\aleph_1$
collections of finite partial functions from $W$ to $\omega$.
Suppose that each $D\in\mathcal D$ has the following properties.
\begin{enumerate}[label=\textup{(\roman*)}]
\item Every finite partial function $d:W\rightharpoonup\omega$
has a finite extension belonging to $D$.
\item Every finite extension of a member of $D$ belongs to $D$.
\end{enumerate}
There is a function $c:W\to\omega$ such that, for every
$D\in\mathcal D$, some $d\in D$ satisfies $d\subseteq c$.
\end{lemma}

\begin{proof}
For each $w\in W$ add the collection of all finite partial functions
whose domain contains $w$ to $\mathcal D$. These collections satisfy
(i) and (ii), because we may give a value to $w$ if it has not yet
received one. There are at most $\aleph_1$ additional collections.
It suffices to prove the lemma for the enlarged family.

\smallskip
\noindent\emph{A countable family of functions.}
Choose an injection $w\mapsto r_w$ from $W$ to $\mathbb R$,
using $|W|\le\aleph_1\le|\mathbb R|$. Consider all functions
$\mathbb R\to\omega$ which are constant on each of finitely many
pairwise disjoint bounded open intervals with rational endpoints
and zero outside their union. There are only countably many such
functions, since each is specified by a finite list of triples
from $\mathbb Q\times\mathbb Q\times\omega$. For any finite set of
distinct points in $\mathbb R$ and any prescribed natural number at
each point, there is such a function with these values. Indeed,
choose rational bounds separating the points, and constant values
on the resulting disjoint intervals, one point in each interval.

Restrict these functions to the points $r_w$ and enumerate the
resulting functions on $W$ as $(c_j)_{j<\omega}$, with each function
repeated infinitely often. For every finite partial function
$d:W\rightharpoonup\omega$, there are infinitely many $j$ such that
$d\subseteq c_j$. This follows from the preceding interpolation
property applied to the points corresponding to $\dom(d)$.

\smallskip
\noindent\emph{Pseudointersections.}
For a finite partial function $d$ and $D\in\mathcal D$, put
\[
 A(d,D)=\{j<\omega:\exists e\in D\ (d\subseteq e\subseteq c_j)\}.
\]
For each $i<\omega$ consider the family
\[
 \mathcal A_i=\{A(d,D):d\subseteq c_i,\ |\dom(d)|<\omega,                         D\in\mathcal D\}.
\]
There are at most $\aleph_1$ members of $\mathcal A_i$, since there
are at most $\aleph_1$ finite subsets of $W$. We verify that every
finite intersection of members of $\mathcal A_i$ is infinite.
Let $A(d_0,D_0),\ldots,A(d_{k-1},D_{k-1})$ be such a finite family.
All $d_j$ are restrictions of the same function $c_i$, so their
union $d$ is a finite partial function. Starting with $d$, use (i)
successively for $D_0,\ldots,D_{k-1}$ to obtain a finite extension
$e$ which belongs to every one of these collections. At each step
(ii) ensures that the extensions preserve membership in the
previous collections. There are infinitely many $m$ with
$e\subseteq c_m$. Each such $m$ belongs to all $A(d_j,D_j)$, as
$e\in D_j$ and $d_j\subseteq e$. Thus the required intersection
is infinite.

By $\mathfrak p>\aleph_1$, for each $i<\omega$ choose an infinite
pseudointersection $L_i$ of $\mathcal A_i$, and write its increasing
enumeration as $(l_i(n))_{n<\omega}$. In particular,
\[
 d\subseteq c_i,\ D\in\mathcal D
 \quad\Longrightarrow\quad
 l_i(n)\in A(d,D)\text{ for all sufficiently large }n,
 \qquad(|\dom(d)|<\omega).
\]

\smallskip
\noindent\emph{A sequence of functions.}
For a finite sequence $t$ of natural numbers write
$t^\frown n$ for the sequence obtained by appending $n$. Define
$i(t)<\omega$ by recursion on the length of $t$, setting
\[
 i(\varnothing)=0,\qquad
 i(t^\frown n)=l_{i(t)}(n).
\]
For each $D\in\mathcal D$, we recursively choose finite partial
functions $d_D(t)\subseteq c_{i(t)}$ for all $t\in\omega^{<\omega}$.
Put $d_D(\varnothing)=\varnothing$. Given $d_D(t)$ and $n<\omega$, if there
is a finite function $e\in D$ such that
\[
 d_D(t)\subseteq e\subseteq c_{i(t^\frown n)},
\]
choose such an $e$ as $d_D(t^\frown n)$. If none exists, put
$d_D(t^\frown n)=\varnothing$. Since $d_D(t)\subseteq c_{i(t)}$,
the pseudointersection property shows that for every $t$ there
is a natural number $b_D(t)$ such that
\[
 n\ge b_D(t)\quad\Longrightarrow\quad
 d_D(t)\subseteq d_D(t^\frown n)\in D.
\]
The set $\omega^{<\omega}$ is countable, being the union of the
sets $\omega^k$ for $k<\omega$. Using a bijection with $\omega$
and the domination consequence of $\mathfrak p>\aleph_1$ proved
above, choose $b:\omega^{<\omega}\to\omega$ such that for each
$D\in\mathcal D$, $b_D(t)\le b(t)$ except for finitely many $t$.
Define $z\in\omega^\omega$ by
\[
 z(n)=b(z\restrict n)\qquad(n<\omega).
\]
Write $t_n=z\restrict n$ and $c^n=c_{i(t_n)}$. For a fixed
$D\in\mathcal D$, the nodes $t_n$ have distinct lengths, so only
finitely many of them can be exceptions to $b_D(t_n)\le b(t_n)$.
Choose $N$ such that this inequality holds for all $n\ge N$.
For such $n$ we have $t_{n+1}=t_n^\frown b(t_n)$, and therefore
\[
 d_D(t_n)\subseteq d_D(t_{n+1})\in D.
\]
Thus $d_D(t_{N+1})\in D$ is a finite function contained in $c^n$
for every $n\ge N+1$.

\smallskip
\noindent\emph{The coloring.}
For every $w\in W$, apply the preceding conclusion to the collection
of finite partial functions whose domains contain $w$. The sequence $(c^n(w))_{n<\omega}$
is therefore eventually constant. Define $c(w)$ to be its eventual value.
For every $D\in\mathcal D$, we have shown that a finite function
$e\in D$ is contained in all $c^n$ from some point onward.
Each $w\in\dom(e)$ then satisfies $c(w)=e(w)$, so $e\subseteq c$.
This proves the lemma.
\end{proof}

\begin{proof}[Proof of Theorem~\ref{m:thm:main}]
\noindent\emph{A coloring of the layers.}

Put $W=\bigcup_{\alpha<\omega_1}B_\alpha$. Since every layer is
countable, $|W|\le\aleph_1$. We seek a coloring $c:W\to\omega$
that determines the images of the vertices of a ray inflation and
the paths for its edges. We use the sets
$A_s$ from Lemma~\ref{lem:p-ladder-bound} for the possible entries of
a ladder at a limit node $s$.

For each $\alpha<\omega_1$, choose the following positive integers,
all distinct within the list for this fixed $\alpha$.
\begin{enumerate}[label=\textup{(\alph*)},leftmargin=2.5em]
\item $a_{s,n}$ for all $s\in S^\alpha$ and $n<\omega$.
These colors will be used for the images of the vertices $(s,n)$.
\item $b_{s,n}$ for all $s\in S^\alpha$ and $n<\omega$.
These colors will be used for the interiors of paths for the
horizontal edges $(s,n)(s,n+1)$.
\item $d^\alpha_{s,n}$ for all successor nodes $s$ of height
$\alpha$ or $\alpha+1$ and $n<\omega$.
These colors will be used in the layer $B_\alpha$ for the interiors
of paths for the successor edges $(s,n)(\pred(s),n)$.
\item $e_{s,n}$ for all limit nodes $s\in S^\alpha$ and $n<\omega$.
These colors will be used for the interiors of paths for ladder edges
with upper endpoint $(s,n)$.
\end{enumerate}
The four collections of indices are countable, because $S^\alpha$
and $S^{\alpha+1}$ are countable. Their colors can therefore be
chosen to be distinct positive integers. We make the choices
separately for each $\alpha$. Colors may be reused in different
layers. The color zero is not one of the colors in (a)--(d).

Fix an enumeration $M_s=\{z_{s,j}:j<\omega\}$ without repetitions for
each $s\in S$. Given a total coloring $c$ of $W$, whenever there is
a $j<\omega$ with $c(z_{s,j})=a_{s,n}$, let
\[
 f_c(s,n)=z_{s,j},\qquad
 j=\min\{i<\omega:c(z_{s,i})=a_{s,n}\}.
\]
The first set of requirements on the coloring will ensure that $f_c$
is defined on all of $S\times\omega$.

Consider a finite partial function $p:W\rightharpoonup\omega$.
We say that $p$ determines the image of $(s,n)$ to be $x$ if
there is $j<\omega$ such that
\[
 \begin{split}
  &x=z_{s,j}\in\dom(p),\qquad p(x)=a_{s,n},\\
  &z_{s,i}\in\dom(p)\text{ and }p(z_{s,i})\ne a_{s,n}
       \qquad(i<j).
 \end{split}
\]
In this case every total coloring $c$ extending $p$ has
$f_c(s,n)=x$. Furthermore, if a finite partial coloring $q$ extends
$p$, then $q$ still determines the image of $(s,n)$ to be $x$.
If $p$ determines the images of two distinct vertices in
$S^\alpha\times\omega$, their images are distinct, because the
corresponding colors in (a) are distinct.

We can extend any finite partial coloring $p$ to one that
determines the image of a given $(s,n)$. Indeed, let $j$ be the
least index such that $z_{s,j}$ does not belong to $\dom(p)$ or
$p(z_{s,j})=a_{s,n}$. Since $\dom(p)$ is finite and the sequence
$(z_{s,i})_{i<\omega}$ consists of distinct vertices, such an index
exists. For each $i<j$ we have $z_{s,i}\in\dom(p)$ and
$p(z_{s,i})\ne a_{s,n}$. If $z_{s,j}$ already belongs to
$\dom(p)$, the image has been determined. Otherwise extend $p$ by
assigning color $a_{s,n}$ to $z_{s,j}$.

To prescribe an image in a layer disjoint from $\dom(p)$, suppose
$t\in S^\delta$, $w\in M_t$ and $\dom(p)\cap B_\delta=\varnothing$.
Write $w=z_{t,j}$ in the fixed enumeration of $M_t$. Extend $p$
by giving color zero to $z_{t,i}$ for all $i<j$ and giving color
$a_{t,n}$ to $w$. Since all these vertices belong to $B_\delta$,
they are outside $\dom(p)$. The extension now determines the
image of $(t,n)$ to be the prescribed vertex $w$.

We define four types of collections of finite partial colorings. Each
collection is closed under extension, since a determined image and
the colors on a chosen path remain unchanged in every extension.
For each collection we show that every finite partial coloring $p$
has an extension in that collection. These are the hypotheses of
Lemma~\ref{lem:p-coloring}.

\medskip
\noindent\emph{The images of the vertices.}
For each $(s,n)\in S\times\omega$, let $\mathcal V(s,n)$ consist
of the finite partial colorings that determine its image. The
preceding argument shows that every finite partial coloring has
an extension in $\mathcal V(s,n)$.

\medskip
\noindent\emph{Horizontal edges.}
Fix $s\in S^\alpha$ and $n<\omega$. Let $\mathcal H(s,n)$ consist
of all finite partial colorings $p$ satisfying the following
requirements.
\begin{enumerate}[label=\textup{(\roman*)},leftmargin=2.5em]
\item $p$ determines the images of $(s,n)$ and $(s,n+1)$ to be
$x$ and $y$, respectively.
\item There is an $x$--$y$ path $P$ in $G[B_\alpha]$ with
$P^\circ\subseteq\dom(p)$ and $p(v)=b_{s,n}$ for every
$v\in P^\circ$.
\end{enumerate}
To obtain an extension of a given finite partial coloring $p$ in
$\mathcal H(s,n)$, first take an extension $q$ that determines the
two images $x$ and $y$. We have $x,y\in M_s$ and $x\ne y$. Put
\[
 Z=\dom(q)\setminus\{x,y\}.
\]
This set is finite and neither $x$ nor $y$ belongs to it. By
Lemma~\ref{m:lem:neighbors}(ii), there is an $x$--$y$ path $P$
in $G[B_\alpha\setminus Z]$. Since a path has no repeated vertices,
its interior does not contain $x$ or $y$. The avoidance of $Z$
therefore implies $P^\circ\cap\dom(q)=\varnothing$. Now extend $q$
by giving color $b_{s,n}$ to all the interior vertices of $P$.
The resulting finite partial coloring is an extension of $p$ in
$\mathcal H(s,n)$.

\medskip
\noindent\emph{Successor edges.}
Fix a successor node $s\in S^\alpha$, where $\alpha=\gamma+1$,
and $n<\omega$. Let $\mathcal U(s,n)$ consist of all finite
partial colorings $p$ satisfying the following requirements.
\begin{enumerate}[label=\textup{(\roman*)},leftmargin=2.5em]
\item $p$ determines the images of $(s,n)$ and $(\pred(s),n)$
to be $x$ and $y$, respectively.
\item There is an $x$--$y$ path $P$ in $G[B_\gamma\cup B_\alpha]$
with $P^\circ\subseteq\dom(p)$ such that
\[
 p(v)=d^\delta_{s,n}
       \qquad(v\in P^\circ\cap B_\delta,\ \delta\in\{\gamma,\alpha\}).
\]
\end{enumerate}
Given a finite partial coloring $p$, extend it to a coloring $q$
that determines the two images. We have
$x\in M_s\subseteq B_\alpha$ and
$y\in M_{\pred(s)}\subseteq B_\gamma$. The disjointness of the
two layers gives $x\ne y$. Put $Z=\dom(q)\setminus\{x,y\}$.
By Lemma~\ref{m:lem:descent}(ii), there is an $x$--$y$ path in
$G[(B_\gamma\cup B_\alpha)\setminus Z]$. Its interior is disjoint
from $\dom(q)$, as in the argument for horizontal edges.
For each $\delta\in\{\gamma,\alpha\}$, give color $d^\delta_{s,n}$
to the interior vertices of this path which lie in $B_\delta$.
Since the two layers are disjoint, these assignments extend $q$
to a finite partial coloring in $\mathcal U(s,n)$.

\medskip
\noindent\emph{Ladder edges.}
Fix a limit node $s\in S^\alpha$, $n<\omega$ and $\beta<\alpha$.
Let $\mathcal L(s,n,\beta)$ consist of all finite partial colorings
$p$ satisfying the following requirements.
\begin{enumerate}[label=\textup{(\roman*)},leftmargin=2.5em]
\item $p$ determines the image of $(s,n)$ to be $x$.
\item There is $t\in A_s$ of height greater than $\beta$ such that
$p$ determines the image of $(t,n)$ to be $w$.
\item There is an $x$--$w$ path $P$ in $G$ such that
$V(P)\setminus\{w\}\subseteq B_\alpha$,
$P^\circ\subseteq\dom(p)$ and $p(v)=e_{s,n}$ for every
$v\in P^\circ$.
\end{enumerate}

Given a finite partial coloring $p$, extend it to a coloring $q$
that determines the image $x$ of $(s,n)$. The set of ordinals
\[
 \{\delta<\alpha:B_\delta\cap\dom(q)\ne\varnothing\}
\]
is finite. Since $\alpha$ is a limit ordinal, we can choose
$\beta'<\alpha$ greater than $\beta$ and every ordinal in this
finite set. Put $Z=\dom(q)\setminus\{x\}$. By
Lemma~\ref{lem:p-ladder-bound}(i), there are $t\in A_s$ of height
$\delta>\beta'$, $w\in M_t$ and an $x$--$w$ path $P$ in $G-Z$
with $V(P)\setminus\{w\}\subseteq B_\alpha$.
Since $\delta<\alpha$ and $\delta>\beta'$, the choice of $\beta'$
implies
\[
 B_\delta\cap\dom(q)=\varnothing.
\]
In particular, $w\notin\dom(q)$. The image $x$
belongs to $B_\alpha$, whereas $w$ belongs to $B_\delta$, so
$x\ne w$.

Use the construction for a prescribed image to extend $q$ to a
finite partial coloring $q'$ that determines the image of $(t,n)$
to be $w$. All vertices in $\dom(q')\setminus\dom(q)$ belong to
$B_\delta$. On the other hand,
\[
 P^\circ\subseteq B_\alpha,\qquad
 P^\circ\cap\dom(q)=\varnothing.
\]
The equality follows from the avoidance of $Z$ and the
fact that $x$ is an endpoint of $P$. Since $B_\alpha$ and
$B_\delta$ are disjoint, the interior of $P$ is disjoint from
$\dom(q')$ as well. Extend $q'$ by assigning color $e_{s,n}$ to
every vertex of $P^\circ$. The resulting finite partial coloring is
an extension of $p$ in $\mathcal L(s,n,\beta)$.

\medskip

There are at most $\aleph_1$ collections of each of the first three
types, since $|S\times\omega|=\aleph_1$. For the fourth kind, there
are at most countably many choices of $n$ and $\beta$ for each
limit node $s$, because $\treeht(s)<\omega_1$. The number of
these collections is therefore at most
$\aleph_1\cdot\aleph_0=\aleph_1$.
By Lemma~\ref{lem:p-coloring}, there is a total coloring
$c:W\longrightarrow\omega$ extending a member of every collection
constructed above.

\medskip
\noindent\emph{The subdivision.}

Since $c$ extends a member of $\mathcal V(s,n)$ for every
$(s,n)\in S\times\omega$, we have a function $f=f_c$ defined
on all of $S\times\omega$. We verify its injectivity. Suppose
$f(s,n)=f(t,m)$. If $s$ and $t$ have different heights, the
two images lie in disjoint layers, which is impossible. If $s$
and $t$ have the same height, then
\[
 a_{s,n}=c(f(s,n))=c(f(t,m))=a_{t,m}.
\]
The distinctness of the colors in (a) for that layer gives
$(s,n)=(t,m)$.

For every horizontal edge $(s,n)(s,n+1)$ we choose a path with
the properties specified in $\mathcal H(s,n)$. Its endpoints are
$f(s,n)$ and $f(s,n+1)$. For every successor edge
$(s,n)(\pred(s),n)$ we choose a path with the properties specified
in $\mathcal U(s,n)$. These choices exist because $c$ extends
members of the collections for the corresponding indices.

For each limit node $s\in S^\alpha$, fix an increasing sequence
$(\beta_n)_{n<\omega}$ cofinal in $\alpha$. We construct a strictly
increasing sequence $(\ell_n(s))_{n<\omega}$ of predecessors of
$s$. With each term we choose a path $P$ from $f(s,n)$ to
$f(\ell_n(s),n)$ whose interior is contained in $B_\alpha$
and has color $e_{s,n}$ everywhere under $c$.

For $n=0$ take a member of $\mathcal L(s,0,\beta_0)$ which is
extended by $c$. Use its predecessor and path to obtain
$\ell_0(s)\in A_s$ of height greater than $\beta_0$ and the
required path for this term. Given the choices for indices $i<n$,
where $n>0$, put
\[
 \xi=\max\{\beta_n,\treeht(\ell_{n-1}(s))\}.
\]
Both ordinals in the maximum are below $\alpha$. Take a member
of $\mathcal L(s,n,\xi)$ extended by $c$. Its predecessor
$t\in A_s$ has height greater than $\xi$. Put $\ell_n(s)=t$
and choose the path supplied by this member. Since $t$ and
$\ell_{n-1}(s)$ lie on the chain of predecessors of $s$,
the inequality of heights gives $\ell_{n-1}(s)<\ell_n(s)$.
Furthermore, $\treeht(\ell_n(s))>\beta_n$ for each $n$.
As the sequence $(\beta_n)_{n<\omega}$ is cofinal in $\alpha$,
so is the sequence of heights of the chosen predecessors.

Let $A$ be the sparse $S$-graph obtained by taking every predecessor
edge and the edges $s\ell_n(s)$ for all limit nodes $s$ and all
$n<\omega$. The ladder entries are strictly increasing and cofinal
below their corresponding nodes, as required by the definition of
a sparse graph. By Lemma~\ref{lem:p-ladder-bound}(ii), for each
$v\in S$ there is a finite set $F_v$ of predecessors of $v$ such
that
\[
 t<v<s,\quad t=\ell_n(s)\ \Longrightarrow\ t\in F_v.
\]
A predecessor edge never crosses a node strictly between its
endpoints, so this proves \eqref{m:eq:star} for $A$.

For each edge $a$ of $\Infl A$, denote its chosen path by $P_a$.
It has positive length because its two endpoints are distinct
images under the injection $f$.

We verify the disjointness of the interiors of the chosen paths
and their disjointness from $\ran(f)$. Suppose that $a$ is an edge
of $\Infl A$ and that $v\in P_a^\circ\cap B_\delta$ for some
$\delta<\omega_1$. By construction, $c(v)$ is the color assigned
in (b), (c), or (d) to the path for this edge in the layer
$B_\delta$. In case (c), the edge has top of height $\delta$
or $\delta+1$, so its color was included in the list for
$B_\delta$. In case (d), the color is assigned to the pair
consisting of the limit node $s$ and the index $n$. Exactly one
ladder edge was chosen for that pair.

If $v$ also belongs to the interior of the path for another edge
$a'$, then $c(v)$ must be the color assigned to the path for $a'$
in the same layer. Distinct edges have distinct path colors in
any layer they can both use, by the distinctness of the colors
in (b)--(d). It follows that $a=a'$. Also, if $v=f(t,m)$ for
some $(t,m)$, then $t\in S^\delta$ and $c(v)=a_{t,m}$ by the
definition of $f$. The colors in (a) are distinct from all path
colors in the list for $B_\delta$, giving a contradiction.
Consequently,
\[
 \begin{split}
 P_a^\circ\cap P_{a'}^\circ&=\varnothing\qquad(a\ne a'),\\
 P_a^\circ\cap\ran(f)&=\varnothing\qquad(a\in E(\Infl A)).
 \end{split}
\]

Let $J$ be the subgraph of $G$ given by
\[
 V(J)=\ran(f)\cup\bigcup_{a\in E(\Infl A)}P_a^\circ,
 \qquad E(J)=\bigcup_{a\in E(\Infl A)}E(P_a).
\]
The injectivity of $f$, the endpoints of the chosen paths and the
disjointness properties just verified show that $J$ is a subdivision
of $\Infl A$.

Finally, every ray of $J$ belongs to the specified end $\eps$.
Indeed, every component of $J-\ran(f)$ is contained in the
interior of one of the selected finite paths. To see this,
each vertex of $J-\ran(f)$ is in exactly one such interior, and
an edge of $J$ with both endpoints outside $\ran(f)$ belongs
to a path with both endpoints of the edge in its interior. Thus
each component of $J-\ran(f)$ is finite. Any ray $R$ of $J$
meets $\ran(f)$ infinitely often. If it met $\ran(f)$ only
finitely often, a tail of $R$ would be contained in one of these
finite components.

Take a finite set $Z\subseteq V(G)$ and choose a tail $R'$ of
$R$ avoiding $Z$. The tail contains a vertex $x=f(s,n)$ for
some $(s,n)\in S\times\omega$. Since $x\in M_s\setminus Z$,
equation \eqref{m:eq:end} implies $x\in K_G(\eps,Z)$.
The tail $R'$ is connected in $G-Z$, so all of its vertices
belong to the same component of $G-Z$ as $x$. Therefore
$V(R')\subseteq K_G(\eps,Z)$. Since this holds for every finite
set $Z$, $R$ represents $\eps$.
\end{proof}

\section*{Use of artificial intelligence}

ChatGPT (OpenAI) was used to help revise the text, expand proof details,
find alternative proofs, and check the arguments. The author is
responsible for the final text and all mathematical claims.

\Needspace{15\baselineskip}

\end{document}